\documentclass[a4paper,12pt,reqno]{amsart}
\usepackage[utf8]{inputenc}
\usepackage{lmodern,amsmath,amssymb,mathtools,amsthm}
\usepackage{amsthm}
\usepackage{wasysym, enumerate, hyperref}
\usepackage{graphics,graphicx,geometry}
\usepackage{xcolor}
\usepackage{mathrsfs}
\usepackage{cleveref}
\usepackage{floatrow,morefloats}
\usepackage{epsfig}
\usepackage{epstopdf}
\usepackage{caption,subcaption}
\usepackage{exscale, relsize}
\usepackage{mathtools}
\usepackage{multirow}
\usepackage{ifthen}
\usepackage{siunitx}

\usepackage{float}
\usepackage{placeins}
\usepackage{booktabs}
\usepackage{subcaption}

\numberwithin{equation}{section}

\newtheorem{theorem}{Theorem}[section]
\newtheorem{proposition}{Proposition}

\newtheorem{remark}{Remark}[section]
\newtheorem{example}{Example}[section]

\newtheorem{open problem}[theorem]{Open Problem}
\makeatletter
\newcommand{\citeNum}[1]{%
	\begingroup
	\let\@cite\@firstofone
	\cite{#1}%
	\endgroup
}
\makeatother
\title{ Differential Characterizations for a class of Sobolev Orthogonal Polynomials on the Unit Circle}

\author{Sourav Majumder$^\dagger$}
\address{$^\dagger$Department of Mathematics\\ Indian Institute of Technology, Roorkee-247667, Uttarakhand, India}
\email{souravmajumder93@gmail.com, sourav\_m@ma.iitr.ac.in}

\author{A. Swaminathan$^{\ddagger\#}$}{\thanks{$\#$ Corresponding author}}
\address{$^\ddagger$Department of Mathematics\\ Indian Institute of Technology, Roorkee-247667, Uttarakhand, India}
\email{mathswami@gmail.com, a.swaminathan@ma.iitr.ac.in}
\allowdisplaybreaks
\bigskip
\begin{document}
	
	\subjclass[2020] {Primary 42C05; Secondary 47A07.}
	\keywords{Sobolev orthogonal polynomials on the unit circle; Differential operators; Weak formulation; Self-adjoint extension; Positive self adjoint operators}
	
	%%%%%%%%%%%%%%%%%%%%%%%%%%%%%%%%%%%%%%%%%%%%ABSTRACT%%%%%%%%%%%%%%%%%%%%%%%%%%%%
\begin{abstract}
In this manuscript, we investigate the differential properties of monic orthogonal polynomials associated with the Sobolev inner product
$$
<f,g>_{\lambda} = \int_{\mathbb{T}}f(z){\overline{g(z)}}d\mu_1(z)+\lambda\int_{\mathbb{T}}f'(z){\overline{g'(z)}}d \mu_2(z),
$$
where $\lambda>0$, and $\mu_1$ and $\mu_2$ are absolutely continuous probability measures on the unit circle with nonzero, bounded Radon-Nikodym derivatives
$w_1$ and $w_2$, respectively. We further assume that $w_2\in C^1({\mathbb{T}})$ and that the Carath\'eodary function associated with $\mu_1$ admits an analytic
extension outside the unit disc. Under these assumptions, we derive non-homogenous second order differential equations satisfied by the corresponding Sobolev Orthogonal
Polynomials and apply them to a class of differential equations on the unit circle. We also investigate the differential operator induced by the Sobolev inner product and formulate the associated differential equation in a weak sense. Using the Lax-Milgram thoerem, we establish the existence and uniqueness of weak solutions. Moreover, we show
that the associated sesquilinear form is densely defined, symmetric, positive and closable, thereby yielding a naturally associated positive self-adjoint operator. Finally, we present several examples to illustrate and support our theoretical results.
	\end{abstract}
	%%%%%%%%%%%%%%%%%%%%%%%%%%%%%%%%%%%%%%%%%%%%%%%%%%%%%%%%%%%%%%%%%%
	
	\maketitle
	\markboth{Sourav Majumder and A. Swaminathan}{Differential Properties }

	%%%%%%%%%%%%%%%%%%%%%%%%%%%%INTRODUCTION%%%%%%%%%%%%%%%%%%%%%%%%%%%%%%%%%%%%%%%%%%
	
	%%%%%%%%%%%%%%%%%%%%%%%%%%%%%%%%%%%%%%%%%%%%%%%%%%%%%%%%%%%%%%%%%%%%%%%%%%%%%%%%%%%%%%%%%%

	\section{Introduction}
	\noindent	One of the primary motivations for studying Sobolev orthogonality lies in its strong connections with spectral methods for solving boundary value problems (see  \cite{1992- Springer-Bernardi-Maday}). However, in the context of the unit circle, only a limited number of works (see \cite{2001-JCAM-Berriochoa-Cachafeiro-Marcellan},\cite{2002-JCAM-Berriochoa-Cachafeiro}) have investigated the relationship between orthogonal polynomials and linear differential operators within the Sobolev framework.
	In \cite{2001-JCAM-Berriochoa-Cachafeiro-Marcellan}, they studied the differential properties of the Sobolev orthogonal polynomials on the unit circle with respect to the inner product of the following type:
	\begin{align}\label{inner product defined in JCAM-2001}
		\langle f,g\rangle_{\lambda}= \int_{|z|=1} f(z)\overline{g(z)} d\mu(z)+\frac{1}{\lambda} \int_{|z|=1} f^{\prime}(z)\overline{g^{\prime}(z)} \frac{dz}{2\pi \iota z},
	\end{align}
	where $\mu$ is a finite positive Borel measure on the unit circle $\mathbb{T}=\{z\in \mathbb{C} : \left|z\right|=1\}$ satisfying the  conditions that its Carath\'eodory function has an analytic extension outside the unit disk and the induced norm is equivalent to the Lebesgue norm in the space $L^2(\mathbb{T})$ with $\lambda$ being a positive real number. Under the above conditions, the authors introduced a differential operator intrinsically linked to the Sobolev inner product, which allows them to obtain  the derivation of a nonhomogeneous second-order differential equation satisfied by the associated sequence of monic Sobolev orthogonal polynomials with respect to the inner product \eqref{inner product defined in JCAM-2001}. Furthermore, in  [\citeNum{2001-JCAM-Berriochoa-Cachafeiro-Marcellan}, Theorem $5$] it is shown that  these Sobolev orthogonal polynomials can be  employed to solve certain type of Dirichlet boundary value problems. Subsequently, in \cite{2002-JCAM-Berriochoa-Cachafeiro}, the authors examined a concrete example inspired by the above  framework, where they had choosen their first measure  as a polynomial modification of the Lebesgue measure. They verified the above mentioned  properties for a class of Sobolev orthogonal polynomials with respect to the inner product of the form
	\begin{align}\label{inner product defined in JCAM-2002}
		\langle f,g\rangle_{\lambda}= \int_{|z|=1} f(z)\overline{g(z)} |B_h(z)|^2 \frac{dz}{2\pi\iota z}+\frac{1}{\lambda} \int_{|z|=1} f^{\prime}(z)\overline{g^{\prime}(z)} \frac{dz}{2\pi \iota z},
	\end{align}
	where $B_h(z)$ is a complex polynomial of degree $h$ such that $B_h(0)\neq 0$, and $\lambda$ was defined as above. In addition to the above results they also provide an alternative solution for the Dirichlet type boundary value problem which they introduced in Corollary $5$ of \cite{2002-JCAM-Berriochoa-Cachafeiro}.
	\newline
	Motivated by the works of \cite{2001-JCAM-Berriochoa-Cachafeiro-Marcellan} and \cite{2002-JCAM-Berriochoa-Cachafeiro}, in the present paper we will investigate the differential properties of a class of Sobolev orthogonal polynomials on the unit circle with respect to an inner product of the following type:
	\begin{align}\label{Sobolev inner product with restrictive conditions on the measure}
		\langle f,g\rangle_{\lambda}= \int_{|z|=1} f(z)\overline{g(z)} d\mu_1(z)+\lambda \int_{|z|=1} f^{\prime}(z)\overline{g^{\prime}(z)} d\mu_2(z),
	\end{align}
	where  $\lambda>0$ as before, and $\mu_1$ and $\mu_2$ are finite positive Borel measures on the unit circle $\mathbb{T}$, satisfying the following conditions:
	\begin{itemize}
		\item $\mu_1, \mu_2$ is absolutely continuous with respect to the normalized Lebesgue measure.
		\item $\int_{|z|=1} w_i(z) dm =1$,  where $w_i(z)=\frac{d\mu_i}{dm}>0$ for $i=1,2$.
		\item  The Radon-Nikodym derivative of the measure $\mu_1$ and $ \mu_2$ satisfies
		\begin{align}\label{boundedness of the Radon-Nikodym derivatives of the measures}
			0<c_j \leq w_{j}(e^{\iota\theta})\leq C_j < \infty, \quad \text{for} \quad j=1,2.
		\end{align}
		and $w_2 \in C^{1}(\mathbb{T})$.
		The above condition implies
		\begin{align}\label{eqn: Bound of Radon-Nikodym ratio }
			0 <m \leq \frac{w_1(e^{\iota \theta})}{w_2(e^{\iota \theta})}\leq M < \infty,
		\end{align}
		and both $\mu_1 , \mu_2$ belongs to the Szeg\"o class.
	\item The Carath\'eodory function corresponding to the measure $\mu_1$ has an analytic extension outside the unit disk.
	\end{itemize}
	Note that, under the  condition \eqref{eqn: Bound of Radon-Nikodym ratio }, $\mu_1$ is abosolutely continuous with respect to $\mu_2$, and $\|.\|_{L^2(d\mu_1)}$  and  $\|.\|_{L^2(d\mu_2)}$ are equivalent. \newline This paper is organized as follows. In Section 2, we introduce a differential operator closely connected with the Sobolev inner product, which allows to obtain a nonhomogeneous second-order linear differential equation satisfied by the corresponding sequence of monic Sobolev orthogonal polynomials.  As a consequence, Section $3$ is devoted to the application of Sobolev orthogonal polynomials to certain linear differential equations on the unit circle, as well as to the verification of several known functional-analytic properties of the corresponding Sobolev orthogonal polynomial system.
	In Section $4$, we provide several examples that demonstrate and further support the main theorems proved in sections $2$ and $3$. In Section $5$, we establish a functional-analytic framework for the associated differential operator. In particular, we derive a weak formulation of the corresponding differential equation, prove existence and uniqueness of weak solutions, and show that the induced Sobolev form gives rise to a positive self-adjoint operator extending the differential operator under consideration.
%%%%%%%%%%%%%%%%%%%%%%%%%%%%%%%%%%%%%%%%%%%%%%%%%%%%%%%%%BIBLIOGRAPHY%%%%%%%%%%%%%%%%%%%%%%%%%%%%%%%%%%%
	\section{Differential properties}
\noindent	Given that $\mu_1$ and $\mu_2$ are finite positive Borel measures on $\mathbb{T}$, we denote the moments for the measures $\mu_{i}$ for $i=1,2$ by
\begin{align*}
	m_n^{(\mu_{i})}=\int_{0}^{2\pi} e^{\iota n \theta}d\mu_{i}(\theta), \quad \text{for} \quad n \in \mathbb{Z}.
\end{align*}
Note that, $m_0^{(\mu_{i})}=1$ for $i=1,2$. We also consider the Carath\'eodory function $F_{\mu_i}$ associated with the measure $\mu_{i}$ by
\begin{align*}
	F_{\mu_i}(z)=1+2 \sum_{k=1}^{\infty} \overline{m_k^{(\mu_{i})}} z^k, \quad \text{for}\quad i=1,2.
\end{align*}
It is well-known that $F_{\mu_i}$'s are  analytic in the unit disk $\mathbb{D}$,  and  $\text{Re}F_{\mu_i}>0$  in $\mathbb{D}$. Moreover, corresponding  Radon-Nikodym derivative $w_i$'s  satisfies
\begin{align*}
	w_{i}(e^{\iota \theta})= \lim_{r \to 1^{-}} \text{Re}F_{\mu_{i}}(re^{\iota \theta}):=\text{Re}F_{\mu_{i}}(e^{\iota \theta}) \quad \text{a.e.} \quad \text{in} \quad [0,2\pi).
\end{align*}
We consider the Carath\'eodry function $F_{\mu_1}$ with respect to the measure $\mu_1$. If  we assume $\displaystyle \limsup_{n \to \infty} \sqrt[n]{\left| m_n^{(\mu_1)}\right|}=\frac{1}{\rho}<1$, then the function $G_{\mu_1}(z)= \frac{1}{2}\left(F_{\mu_1}(z)+\overline{F_{\mu_1}(\frac{1}{\overline{z}})}\right) \in \mathscr{H}(A_{\rho})$, where $A_{\rho}$
is the annulus $A_{\rho}= \{z: \frac{1}{\rho}<|z|<\rho\}$. Using the above, we can write the inner product \eqref{Sobolev inner product with restrictive conditions on the measure} as
\begin{align*}
	\langle f,g\rangle_{\lambda}= \int_{0}^{2\pi} f(e^{\iota \theta})\overline{g(e^{\iota \theta})} G_{\mu_1}(e^{\iota \theta})\frac{d\theta}{2\pi}+\lambda \int_{0} ^{2\pi}f^{\prime}(e^{\iota \theta})\overline{g^{\prime}(e^{\iota \theta})} w_2(e^{\iota \theta})\frac{d\theta}{2\pi},
\end{align*}
or equivalently,
\begin{align*}
	\langle f,g\rangle_{\lambda}=	\langle fG_{\mu_1},g\rangle_{\frac{d\theta}{2\pi}}+\lambda 	\langle f^{\prime},g^{\prime}\rangle_{L^2(d\mu_2(\theta))}.
\end{align*}
Next, in order to define the domain of a linear differential operator, we will introduce some appropriate spaces. First, we consider the  Hardy space on the unit disk $\mathbb{D}$, which is  defined by
\begin{align*}
	H^2(\mathbb{D})=\left\{ f \in \mathscr{H}(\mathbb{D}); \quad f(z)=\sum_{n=0}^{\infty}a_n z^n \text{ for } z \in \mathbb{D} \quad \text{and} \quad \sum_{n=0}^{\infty}|a_n|^2< +\infty\right\},
\end{align*}
which is a Hilbert space with norm $\|f\|_{H^2(\mathbb{D})}=\left(\sum_{n=0}^{\infty}|a_n|^2\right)^{1/2}$. In fact, it is isometric to the linear subspace
\begin{align*}
	L_{+}^{2}=\left\{g \in L^2(\mathbb{T}): \int_{0}^{2\pi}g(e^{\iota \theta})e^{-\iota n \theta}\frac{d\theta}{2\pi}=0 \quad \text{for}\quad n=1,2,\ldots\right\}.
\end{align*}
We also introduce the Hardy-Sobolev space on $\mathbb{D}$ by
\begin{align*}
	HS^2(\mathbb{D})=\left\{f \in H^2(\mathbb{D});  f^{\prime} \in H^2(\mathbb{D}) \right\},
\end{align*}
which is again a Hilbert space with the norm
\[
\begin{aligned}
	\|f\|^2_{HS^2(\mathbb{D})}= \|f\|^2_{\frac{d\theta}{2\pi}}+\|f^{\prime}\|^2_{\frac{d\theta}{2\pi}}=\sum_{n=0}^{\infty}\left(n^2+1\right) \left|a_n\right|^2.
\end{aligned}
\]
In this context, we also define  the weighted Hardy space $H_{w_2}^2(\mathbb{D})$  by
\begin{align*}
	H_{w_2}^2(\mathbb{D})=\left\{ f (z)\in H(\mathbb{D}): \sup_{0\leq r<1} \int_{0}^{2\pi}\left|f(re^{\iota \theta})\right|^2 w_2(e^{\iota \theta})\frac{d\theta}{2\pi} < \infty \right\},
\end{align*}	
which is a Hilbert space with respect to the norm
\begin{align*}
	\|f\|_{H_{w_2}^2(\mathbb{D})}=  \left(\sup_{0\leq r<1} \int_{0}^{2\pi}\left|f(re^{\iota \theta})\right|^2 w_2(e^{\iota \theta})\frac{d\theta}{2\pi}\right)^{1/2}.
\end{align*}
\begin{remark}
 Since $\log w_2 \in L^1$, the outer function
		\begin{align*}
			D(w_2,z)=\exp\left( \int_{0}^{2\pi} \frac{e^{\iota\theta}+z}{e^{\iota \theta}-z}\log(w_2(e^{\iota \theta}))\frac{d\theta}{4\pi}\right)
		\end{align*}
		is defined for $|z|<1$ and satisfies
		\begin{align*}
			\left| D(w_2,e^{\iota \theta})\right|^2= w_2(e^{\iota \theta}) \quad \text{a.e}\quad \text{on} \quad \mathbb{T}.
		\end{align*}
		So we have $\|f(z)\|_{H_{w_2}^2(\mathbb{D})}=\| D(w_2,z)f(z)\|_{H^2(\mathbb{D})}$. This means  $f(z) \in H_{w_2}^2\left(\mathbb{D}\right)$ if, and only if,  $D(w_2,z)f(z) \in H^2(\mathbb{D})$.
	\end{remark}
	\begin{remark}
		Since \(w_2 \ge c > 0\),
		\begin{align*}
			\|f\|_{H^2\left(\mathbb{D}\right)}\leq\frac{1}{\sqrt{c}}	\|f\|_{H^2(w_2)}.
		\end{align*}
		Thus $ f \in H^2\left(\mathbb{D}\right) $. By Fatou's theorem,
		\begin{align*}
			f\left(re^{i\theta}\right) \to f(e^{i\theta}) \quad\text{a.e. as } r \to1^{-}.
		\end{align*}
		Hence in terms of the boundary function
		\begin{align*}
			\|f\|_{H^2(w_2)}=\left(	\int_{\mathbb{T}} |f(\zeta)|^2 w_2(\zeta)\,dm(\zeta)\right)^{1/2}.
		\end{align*}
	\end{remark}
\begin{proposition}\label{Identification of the weighted Hardy space}
	$H_{w_2}^2(\mathbb{D}) = \left(D(w_2,z)\right)^{-1}H^2(\mathbb{D})$.
\end{proposition}
\begin{proof}
	
	Define a map
	$ \mathscr{U} : H^2(\mathbb{D}) \rightarrow H_{w_2}^2\left(\mathbb{D}\right)$  by
	\begin{align*}
		\mathscr{U}(g(z)):= \frac{g(z)}{D(w_2,z)}.
	\end{align*}
	Note that
	\begin{align}\label{isometry eqn}
		\|\mathscr{U}(g(z))\|^2_{H_{w_2}^2(\mathbb{D})}= \int_{0}^{2 \pi} \frac{\left|g(e^{\iota \theta})\right|^2}{|D(w_2,e^{\iota \theta})|^2} w_2(e^{\iota \theta}) \frac{d\theta}{2 \pi}.
	\end{align}
	Since  $\log w_2 \in L^1$, that is $\mu_2$ is in the Szeg\"o class, the outer function
	\begin{align*}
		D(w_2,z)=\exp\left( \int_{0}^{2\pi} \frac{e^{\iota\theta}+z}{e^{\iota \theta}-z}\log(w_2(e^{\iota \theta}))\frac{d\theta}{4\pi}\right)
	\end{align*}
	is defined for $|z|<1$  and satisfies
	\begin{align}\label{szego function and weight function relation}
		| D(w_2,e^{\iota \theta})|^2 = w_2(e^{\iota \theta}).
	\end{align}
	Using \eqref{szego function and weight function relation} in \eqref{isometry eqn}, we get
	\begin{align*}
		\|\mathscr{U}(g(z))\|^2_{H_{w_2}^2(\mathbb{D})} = \int_{0}^{2 \pi} |g(e^{\iota \theta})|^2\frac{d\theta}{2 \pi}= \|g\|^2_{H^2(\mathbb{D})}.
	\end{align*}
	This implies $\mathscr{U}$ is an isometry and hence it is one-one. To show $\mathscr{U}$ is surjective, we  define  $g(z):= D(w_2, z) f(z)$. Note that
	\begin{align*}
		\int_{0}^{2 \pi } |g(e^{\iota \theta})|^2 \frac{d \theta}{2 \pi} = \int_{0}^{2 \pi } |f(e^{\iota \theta})|^2 |D(w_2, e^{\iota \theta})|^2 \frac{d\theta}{2 \pi}= \int_{0}^{2 \pi} |f(e^{\iota \theta})|^2 w_2(e^{\iota \theta})\frac{d\theta}{2 \pi}< \infty.
	\end{align*}
	So, $g \in H^2(\mathbb{D})$. Hence proved.
\end{proof}
\noindent Like the classical Hardy space theory, we can now define
$L_{+}^2(d\mu_2)$ as
\begin{align*}
	L_{+}^2(d\mu_2)=\left\{ f\in L^2(d\mu_2) : \hat{f}(n)=0, \quad \forall n <0\right\},
\end{align*}
where $\hat{f}(n)= \int_{\mathbb{T}} f(\xi)e^{-\iota n \xi} dm(\xi)$. More precisely, we can write
\begin{align*}
		L_{+}^2(d\mu_2) = L^2(d\mu_2) \cap H^2\left(\mathbb{T}\right)
\end{align*}
or
\begin{align*}
		L_{+}^2(d\mu_2) = \overline{\text{span}}^{L^2\left(d\mu_2\right)}\left\{z^n : n \geq 0\right\}.
\end{align*}
\begin{proposition}\label{isometry between weighted hardy space and non-negative weighted L2 space}
	$H_{w_2}^2(\mathbb{D})$ is isomorphic to $L_{+}^2(d\mu_2)$.
\end{proposition}
\begin{proof}
	Define $S: H^2_{w_2}(\mathbb{D}) \rightarrow L^2_{+}(d\mu_2)$, by
	\begin{align*}
		S(f) := \lim_{r \to 1^{-}}f(re^{\iota \theta})=f(e^{\iota \theta}).
	\end{align*}
	Note that, the boundary value limit of $ f \in H^2_{w_2}(\mathbb{D})$ will exists by standard Fatou's theorem for Hardy spaces on the unit disk and by Proposition \ref{Identification of the weighted Hardy space}. In fact,  $f(e^{\iota \theta}) = \frac{g(e^{\iota \theta)}}{D(w_2, e^{\iota \theta})},$ where $g(e^{\iota \theta})$ is the non tangential boundary limit of the function $g \in H^2\left(\mathbb{D}\right)$ and $\tilde{f} \in L_{+}^2(d\mu_2)$. Clearly,
	\begin{align*}
		\|S(f)\|_{L_{+}^2(d\mu_2)}= \int_{0}^{2 \pi} |f(e^{\iota \theta})|^2 w_2(e^{\iota \theta})\frac{d\theta}{2 \pi}= \|f\|^2_{H^2_{w_2}(\mathbb{D})}.
	\end{align*}
	Now, let $f(z) \in  L_{+}^2(d\mu_2)$ and define $g(z) := f(z) D(w_2,z)$. Then it is easy to see that $ g(z) \in L_{+}^2(\mathbb{T}) .$ So, there exist $G(z) \in H^2(\mathbb{D})$ such that its non tangential limit function is $g$. Set $F(z)=\frac{G(z)}{D(w_2,z)}$, then $F(z) \in  H^2_{w_2}(\mathbb{D})$, and its non-tangential limit function is exactly $f(z)$.
\end{proof}
\begin{remark}
		By the given conditions on the measure $\mu_2$, it can easily be seen that
		\begin{enumerate}
			\item[\rm (1)]  $\|.\|_{L^2(\mathbb{T})}$ and $\|.\|_{L^2(d\mu_2)}$ are equivalent.
			\item [\rm (2)]$\|.\|_{H^2(\mathbb{D})} $ and $\|.\|_{H_{w_2}^2(\mathbb{D})}$ are equivalent.
		\end{enumerate}
	\end{remark}
	\begin{remark}
		Consider the weight function $w_2(e^{\iota \theta})= |1-e^{\iota \theta}|^2$. Clearly $\log w_2 \in L^1(\mathbb{T})$. The corresponding Szeg\"o function is given by $D(w_2,z)=1-z$.  We identify the  weighted Hardy space with respect to $w_2$ as
		\begin{align*}
			H_{w_2}^2(\mathbb{D})=\left\{ \frac{g(z)}{1-z} : g(z) \in H^2(\mathbb{D})\right\}.
		\end{align*}
		Then clearly $ f(z)=\frac{1}{1-z} \in 	H_{w_2}^2(\mathbb{D})$. Now, we will show that $f^{\prime}(z) = \frac{1}{(1-z)^2} \notin H_{w_2}^2(\mathbb{D})$.
		\begin{align*}
			\int_{0}^{2\pi} | f^{\prime}(e^{\iota \theta})|^2 w_2(e^{\iota \theta}) \frac{d\theta}{2\pi}&= \int_{0}^{2\pi} \frac{1}{|1-e^{\iota \theta}|^2} \frac{d\theta}{2\pi}= \int_{0}^{2\pi} \frac{1}{2(1- cos\theta)} \frac{d\theta}{2\pi}\\& \geq \int_{0}^{2\pi} \frac{1}{\theta^2} \frac{d\theta}{2\pi}= \lim_{\epsilon \to 0} \int_{\epsilon}^{2\pi} \frac{1}{\theta^2} \frac{d\theta}{2\pi}=\infty.
		\end{align*}
	 	This gives $f^{\prime}(z) \notin H_{w_2}^2(\mathbb{D})$.
	\end{remark}
	\noindent We now define the weighted Sobolev-Hardy space $HS^2_{w_2}(\mathbb{D})$ by
	\begin{align*}
		HS^2_{w_2}(\mathbb{D})= \left\{ f(z) \in H_{w_2}^2(\mathbb{D}): f^{\prime}(z) \in H_{w_2}^2(\mathbb{D})\right\},
	\end{align*}
	which is again a Hilbert space with respect to the norm
	\begin{align*}
		\|f\|^2_{HS^2_{w_2}(\mathbb{D})}= \int_{0}^{2\pi} \left|f(e^{\iota \theta})\right|^2 w_2(e^{\iota \theta})\frac{d\theta}{2\pi}+\int_{0}^{2\pi} \left|f^{\prime}(e^{\iota \theta})\right|^2w_2(e^{\iota \theta}) \frac{d\theta}{2 \pi}.
	\end{align*}
	Note that from the conditions of  measure defined earlier, the Sobolev inner product $\|.\|_{\lambda}$ and the Hardy-Sobolev norm $\|.\|_{HS^2_{w_2}(\mathbb{D})}$ are equivalent.
			\begin{proposition}\label{density of the analytic poly w.r.to weighted hardy sobolev norm }
			The set of analytic polynomials are dense in $HS^2_{w_2}(\mathbb{D})$. That is
			\begin{equation*}
				\overline{\text{span}\{ 1,z,z^2,\ldots\}}^{\|.\|_{HS^2_{w_2}(\mathbb{D})}}= HS^2_{w_2}(\mathbb{D}).
			\end{equation*}
				\end{proposition}
		\begin{proof}
			To see this, it is enough to show that analytic polynomials are dense in $HS^2(\mathbb{D})$. Let $f \in HS^2(\mathbb{D})$. Then we can write $f(z)= \sum_{k=0}^{\infty} a_k z^k$ and
			\begin{equation*}
				f \in HS^2(\mathbb{D}) \implies \sum_{k=0}^{\infty} (1+k^2)|a_k|^2 < \infty ,
			\end{equation*}
			which again implies
			\begin{equation}\label{Conditions on the coefficients ak}
				\sum_{k=0}^{\infty} |a_k|^2 < \infty \quad \text{and} \quad \sum_{k=1}^{\infty} k^2 |a_k|^2<\infty.
			\end{equation}
			Now consider $P_N(z)= \sum_{k=0}^{N}a_k z^k$. Then
			\begin{equation}\label{approximation of f by P_N in L2-norm}
				\| f(z)- P_N(z)\|^2_{L^2(\mathbb{T})}= \sum_{k=N+1}^{\infty} |a_k|^2 \to 0 \quad \text{as} \quad N \to \infty
			\end{equation}
			by \eqref{Conditions on the coefficients ak}. Again using \eqref{Conditions on the coefficients ak}, we have
			\begin{equation}\label{approximation of the derivative of f by derivatve of P_N in L2-norm}
				\| f^{\prime}(z) - P^{\prime}_N(z)\|^2_{L^2(\mathbb{T})}= \sum_{k=N+1}^{\infty} k^2 |a_k|^2 \to 0 \quad \text{as} \quad N \to \infty.
			\end{equation}
			Using \eqref{approximation of f by P_N in L2-norm} and \eqref{approximation of the derivative of f by derivatve of P_N in L2-norm}, we have
			\begin{equation*}
				\|f(z)-P_N(z)\|^2_{HS^2(\mathbb{D})}= \|f(z)-P_N(z)\|^2_{L^2(\mathbb{T})} +\|f^{\prime}(z)-P^{\prime}_N(z)\|^2_{L^2(\mathbb{T})} \to 0
			\end{equation*}
			as $ N \to \infty$. Hence, analytic polynomials are  dense in $HS^2(\mathbb{D})$. Now, the final result follows from the norm equivalance between  $\|.\|_{HS^2(\mathbb{D})}$ and $\|.\|_{HS^2_{w_2}(\mathbb{D})}$.
	\end{proof}
	
			\begin{remark}\label{equivalance of  norm and denseness of the nalytic polynomials}
			From Proposition \ref{density of the analytic poly w.r.to weighted hardy sobolev norm } and norm equivalance between $\|.\|_{HS^2_{w_2}(\mathbb{D})}$ and $\|.\|_{\lambda}$ it can be inferred that the analytic polynomials are dense in $(HS^2_{w_2}(\mathbb{D}), \|.\|_{\lambda})$.
		\end{remark}
		\vspace{0.4cm}
		\noindent We define the linear operator  $\mathscr{L}:\mathscr{D}(\mathscr{L})\rightarrow L^2\left( d\mu_2\right)$ by
		\begin{align}\label{linear diffeential operator}
			\mathscr{L}(f(z))=\lambda\left(z^2f^{\prime\prime}(z)+\left[z+z^2\frac{w_2^{\prime}(z)}{w_2(z)}\right]f^{\prime}(z)\right)+\frac{G_{\mu_1}(z)}{w_2(z)}f(z),
		\end{align}
		where
		\begin{align*}
			\mathscr{D}(\mathscr{L}) = \{ f \in HS^2_{w_2}(\mathbb{D}) : \mathscr{L}(f)\in L^2(d\mu_2)\}.
		\end{align*}
	\noindent 	Now, using the above observations we obtain the following important results.
		\begin{theorem}\label{Main Theorem 1}
			The linear differential operator $\mathscr{L}:\mathscr{D}(\mathscr{L})\rightarrow L^2\left(d\mu_2\right)$, defined by
			\begin{align*}
				\mathscr{L}(f(z))=\lambda\left(z^2f^{\prime\prime}(z)+\left[z+z^2\frac{w_2^{\prime}(z)}{w_2(z)}\right]f^{\prime}(z)\right)+\frac{G_{\mu_1}(z)}{w_2(z)}f(z)
			\end{align*}
			satisfies
			\begin{enumerate}
				\item[\rm (1)] $\forall f,g \in \mathscr{D}(\mathscr{L}) \quad \langle f,g\rangle_{\lambda}=\langle\mathscr{L}(f) ,g\rangle_{L^2(d\mu_2)}.$
				\item [\rm (2)]$\mathscr{L}$ is injective.
				\item[\rm (3)] $\forall f, g \in \mathscr{D}({\mathscr{L}})  \quad \langle\mathscr{L}(f) ,g\rangle_{L^2(d\mu_2)}= \langle f ,\mathscr{L}(g)\rangle_{L^2(d\mu_2)}$.
			\end{enumerate}
		\end{theorem}
		\begin{proof}
For the first part, a direct computation gives 		
\[
\begin{aligned}
I &= \displaystyle\int_{0}^{2\pi}
					f'\left(e^{\iota\theta}\right)
					\overline{g'\left(e^{\iota\theta}\right)}
					w_2(e^\theta)\frac{d\theta}{2\pi}\\
&= \displaystyle\int_{0}^{2\pi}
					e^{\iota\theta}f'\left(e^{\iota\theta}\right)
					\overline{g'\left(e^{\iota\theta}\right)e^{\iota\theta}}
					w_2(e^\theta)\frac{d\theta}{2\pi}
					=\frac{1}{2\pi} e^{\iota \theta}f^{\prime}(e^{\iota \theta})w_2(e^{\theta})\iota \overline{g(e^{\iota \theta})}\big|_{0}^{2\pi}\\
& \quad -\int_{0}^{2\pi}\iota \overline{g(e^{\iota \theta})}w_2(e^{\iota \theta})\left(\iota e^{\iota \theta}f^{\prime}(e^{\iota\theta})+\iota e^{2\iota \theta}f^{\prime\prime}(e^{\iota \theta})\right)\frac{d\theta}{2\pi}-\int_{0}^{2\pi} \iota \overline{g(e^{\iota\theta})}w_2^{\prime}(e^{\iota\theta})\iota e^{\iota \theta} e^{\iota \theta} f^{\prime}(e^{\iota \theta})\frac{d\theta}{2\pi}\\
&=\int_{0}^{2\pi} \left(e^{\iota \theta}f^{\prime}(e^{\iota\theta})+e^{2\iota \theta}f^{\prime \prime}(e^{\iota \theta})\right)w_2(e^{\iota \theta})\overline{g(e^{\iota \theta})}\frac{d\theta}{2\pi}+ \int_{0}^{2\pi} \overline{g(e^{\iota \theta})}w_2^{\prime}(e^{\iota \theta})e^{2\iota \theta}f^{\prime}(e^{\iota \theta}) \frac{d\theta}{2\pi}\\
&=\int_{0}^{2\pi} \left(e^{\iota \theta}f^{\prime}(e^{\iota\theta})+e^{2\iota \theta}f^{\prime \prime}(e^{\iota \theta})\right)w_2(e^{\iota \theta})\overline{g(e^{\iota \theta})}\frac{d\theta}{2\pi}+\frac{1}{\iota} \int_{0}^{2\pi} \overline{g(e^{\iota \theta})}w_2^{\prime}(e^{\iota \theta})\iota e^{2\iota \theta}f^{\prime}(e^{\iota \theta}) \frac{d\theta}{2\pi}.
\end{aligned}
\]
\noindent	So, we get
\begin{align*}
I&= \int_{0}^{2\pi} \left(e^{\iota \theta}f^{\prime}(e^{\iota\theta})+e^{2\iota \theta}f^{\prime \prime}(e^{\iota \theta})\right)w_2(e^{\iota \theta})\overline{g(e^{\iota \theta})}\frac{d\theta}{2\pi}+\int_{0}^{2\pi}e^{2\iota \theta}f^{\prime}(e^{\iota \theta})\overline{g(e^{\iota \theta})}w_2^{\prime}(e^{\iota \theta})\frac{d\theta}{2 \pi}\\
&=\int_{0}^{2\pi} \left[e^{2\iota \theta}f^{\prime\prime}(e^{\iota \theta})+e^{\iota \theta}f^{\prime}(e^{\iota \theta})+e^{2\iota \theta}f^{\prime}(e^{\iota \theta})\frac{w^{\prime}_2(e^{\iota \theta})}{w_2(e^{\iota \theta})}\right]\overline{g(e^{\iota \theta})}w_2(e^{\iota \theta})\frac{d\theta}{2 \pi }\\
&=\int_{0}^{2\pi}\left[e^{2\iota \theta}f^{\prime\prime}(e^{\iota \theta})+\left(e^{\iota \theta}+e^{2\iota \theta}\frac{w_2^{\prime}(e^{\iota \theta})}{w_2(e^{\iota \theta})}\right)f^{\prime}(e^{\iota \theta})\right]\overline{g(e^{\iota \theta})}w_2(e^{\iota \theta})\frac{d\theta}{2\pi}.
\end{align*}
\noindent	\textbf{Claim}: $\langle\mathscr{L}(f) ,g\rangle_{L^2(d\mu_2)}=\langle f,g\rangle_{\lambda}$. \newline
$
\displaystyle
	\langle\mathscr{L}(f) ,g\rangle_{L^2(d\mu_2)}
$
\[
\begin{aligned}
&=\left\langle \lambda\left(z^2f^{\prime\prime}(z)+\left[z+z^2\frac{w_2^{\prime}(z)}{w_2(z)}\right]f^{\prime}(z)\right)+\frac{G_{\mu_1}(z)}{w_2(z)}f(z), g(z)\right\rangle_{L^2(d\mu_2)}\\
&=\lambda\left\langle z^2f^{\prime\prime}(z)+\left[z+z^2\frac{w_2^{\prime}(z)}{w_2(z)}\right]f^{\prime}(z),g(z)\right \rangle_{L^2(d\mu_2)}+\left\langle\frac{G_{\mu_1}(z)}{w_2(z)}f(z),g(z)  \right\rangle_{L^2(d\mu_2)}\\
&=\int_{|z|=1} f(z)\overline{g(z)}G_{\mu_1}(z)\frac{dz}{2\pi\iota z}+\lambda \int_{|z|=1}f^{\prime}(z)\overline{g^{\prime}(z)} w_2(z)\frac{dz}{2\pi\iota z}\\
&=\int_{|z|=1}f(z)\overline{g(z)} d\mu_1 +\lambda \int_{|z|=1}f^{\prime}(z)\overline{g^{\prime}(z)} w_2(z)\frac{dz}{2\pi\iota z}= \langle f(z), g(z)\rangle_{\lambda}.
\end{aligned}
\]
This proves the first part. Now, If $f \in \mathscr{D}(\mathscr{L})$ be such that $\mathscr{L}(f)=0$, then
\begin{align*}
\langle f,f\rangle_{\lambda}=\langle\mathscr{L}(f) ,f\rangle_{L^2(d\mu_2)}=0.
\end{align*}
implies $f=0$, which proves the second part. The third part follows immediately from the first part. This completes the proof.
\end{proof}
\noindent	
Let $\{\Psi_n(z)\}_{n\geq 0}$ be the sequence of monic orthogonal polynomials with respect to the $\langle ., .\rangle_{\lambda}.$ Then, we can write $\Psi_n(z)$ as
\begin{align}\label{Taylor form of Sobolev polynomials}
		\Psi_n(z)= z^n+ \sum_{j=1}^{n}\frac{\Psi_n^{(n-j)}(0)}{(n-j)!} z^{n-j}.
\end{align}
We now derive the second-order differential equation satisfied by each polynomial in this sequence. For this purpose, let  $H(z) \in \mathscr{H}(A_{\rho})$ that admits a Laurent series expansion of the form
\begin{align}\label{Laurent expansion}
	H(z)= \sum_{k \in \mathbb{Z}} C_k z^k = \sum_{k<0} C_k z^k +\sum_{k=0}^{n-1} C_k z^k + \sum_{k\geq n } C_k z^k,
\end{align}
where the coefficents are given by
\begin{align*}
	C_{-k}= m_{n+k}^{(\mu_1)}+ \sum_{j=1}^{n} \frac{\Psi^{(n-j)}_n(0)}{(n-j)!} m_{n+k-j}^{(\mu_1)},\quad \text{for} \quad k\geq 1,
\end{align*}
$$
C_k = \begin{cases}
	m^{(\mu_1)}_{n-k} + \sum_{j=1}^{n} \frac{\Psi_n^{(n-j)}(0)}{(n-j)!} \overline{m^{(\mu_1)}_{k+j-n}} , & \text{for } 0\leq k\leq n-1\\[3mm]
	\overline{m_{k-n}^{(\mu_1)}}+ \sum_{j=1}^{n}\frac{\Psi_n^{(n-j)}(0)}{(n-j)!} \overline{m_{j+k-n}^{(\mu_1)}}, & \text{for }   k > n\\
	\| \Psi_n(z)\|^2_{\lambda}	, & \text{for } k=n.
\end{cases}
$$
and also satisfies the following orthogonality condition
\begin{align*}
	\int_{|z|=1}H(z)\overline{z}^j w_2(z) \frac{dz}{2\pi\iota z}=0 \quad \text{for} \quad j=0,1,\ldots, n-1.
\end{align*}
	\begin{theorem}\label{Main Theorem Differential equation }
	
	Let $H(z)$ be as defined in \eqref{Laurent expansion}. Then, for each natural number $n$, the polynomial $\Psi_n(z)$ satisfies the non homogeneous second order linear differential equation:
		\begin{align*}
		\lambda\left(z^2f^{\prime\prime}(z)+\left[z+z^2\frac{w_2^{\prime}(z)}{w_2(z)}\right]f^{\prime}(z)\right)+\frac{G_{\mu_1}(z)}{w_2(z)}f(z)= H(z),
	\end{align*}
	that is,
	\begin{align*}
		\mathscr{L}(f(z))= H(z).
	\end{align*}
	\end{theorem}
	\begin{proof}
		Since $\left\{z^k\right\}_{k \in \mathbb{Z}}$ are dense in $L^2(\mathbb{T})$,  we can say that the Laurent polynomials are also dense in $L^2\left(d\mu_2\right)$. So, we can write
		\begin{align*}
			\mathscr{L}\left(\Psi_n(z)\right)= \sum_{k \in \mathbb{Z}} C_k z^k = \sum_{k<0} C_k z^k +\sum_{k=0}^{n-1} C_k z^k + \sum_{k\geq n } C_k z^k .
		\end{align*}
		 Note  that
		\begin{align*}
			\langle \mathscr{L}\left(\Psi_n(z)\right), z^j\rangle_{w_2(z)\frac{dz}{2\pi\iota z}}=\langle \Psi_n(z), z^j \rangle_{\lambda} =0
		\end{align*}
		for $j=0,1,\ldots, n-1$. We have the following orthogonality condition:
		\begin{align*}
			\int_{|z|=1} \mathscr{L}(\Psi_n(z)) \overline{z}^j w_2(z) \frac{dz}{2\pi\iota z}=0, \quad \text{for} \quad j=0,1,\ldots , n-1.
		\end{align*}
		For $ k \in \mathbb{Z}$, the Fourier coefficients $C_k$'s are given by
		\begin{align*}
			C_k= \frac{\langle \mathscr{L}\left(\Psi_n(z)\right), z^k\rangle_{d\mu_2}}{\langle z^k, z^k\rangle_{L^2(d\mu_2)}}.
		\end{align*}
		As $\langle z^k, z^k\rangle_{L^2(d\mu_2)}=1$, we can write the above as
		\begin{align*}
			C_k= \langle \mathscr{L}\left(\Psi_n(z)\right), z^k\rangle_{L^2(d\mu_2)}.
		\end{align*}
		Since
		\begin{align*}
			\Psi_n(z)= z^n+ \sum_{j=1}^{n}\frac{\Psi_n^{(n-j)}(0)}{(n-j)!} z^{n-j},
		\end{align*}
		for $k<0$, we can write $\sum_{k<0}C_k z^k = \sum_{k=1}^{\infty}C_{-k}z^{-k} $.  By using this we can write
		\begin{align*}
			C_{-k} = \langle  \mathscr{L}(\Psi_n(z)), z^{-k}\rangle_{L^2(d\mu_2)}=
			\langle  \Psi_n(z),z^{-k}\rangle_{\lambda}= \langle z^{k}\Psi_n(z),1\rangle_{\lambda}.
		\end{align*}
		Since
		\begin{align*}
			z^k\Psi_n(z)= z^{n+k}+ \sum_{j=1}^{n}\frac{\Psi_n^{(n-j)}(0)}{(n-j)!} z^{n+k-j},
		\end{align*}
		we have
		\begin{align*}
			\langle z^k \Psi_n(z),1\rangle_{\lambda}= \langle z^{n+k},1\rangle_{\lambda} + \sum_{j=1}^{n}\frac{\Psi_n^{(n-j)}(0)}{(n-j)!} \langle z^{n+k-j} ,1 \rangle_{\lambda}=
			m^{(\mu_1)}_{n+k}+ \sum_{j=1}^{n} \frac{\Psi^{(n-j)}_n(0)}{(n-j)!} m_{n+k-j}^{(\mu_1)}.
		\end{align*}
		Therefore, we get
		\begin{align*}
			C_{-k}= m_{n+k}^{(\mu_1)}+ \sum_{j=1}^{n} \frac{\Psi^{(n-j)}_n(0)}{(n-j)!} m_{n+k-j}^{(\mu_1)}, \quad \text{for} \quad k\geq 1.
		\end{align*}
		For $k>n$, it is easy to see that
		\begin{align*}
			C_k= \langle \mathscr{L}(\Psi_n(z)) , z^k \rangle_{L^2(d\mu_2)}=
			\langle \Psi_n(z), z^k\rangle_{\lambda}= \langle z^{-k} \Psi_n(z),1 \rangle_{\lambda}.
		\end{align*}
		As
		\begin{align*}
			z^{-k} \Psi_n(z) = z^{n-k} + \sum_{j=1}^{n} \frac{\Psi_n^{(n-j)}(0)}{(n-j)!} z^{n-k-j},
		\end{align*}
		we have
		\newline
			$
		\displaystyle
			\langle z^{n-k} + \sum_{j=1}^{n} \frac{\Psi_n^{(n-j)}(0)}{(n-j)!} z^{n-k-j} , 1\rangle_{\lambda}
		$
		\begin{align*}
		& = \langle z^{n-k},1\rangle_{L^2(d \mu_1)}+ \sum_{j=1}^{n} \frac{\Psi_n^{(n-j)}(0)}{(n-j)!} \langle z^{n-k-j},1\rangle_{L^2(d \mu_1)}\\&= m_{n-k}^{(\mu_1)}+\sum_{j=1}^{n} \frac{\Psi_n^{(n-j)}(0)}{(n-j)!} m_{n-k-j}^{(\mu_1)}=
			\overline{m_{k-n}^{(\mu_1)}}+ \sum_{j=1}^{n}\frac{\Psi_n^{(n-j)}(0)}{(n-j)!} \overline{m_{j+k-n}^{(\mu_1)}}
		\end{align*}
		and for $k=n$,
		\begin{align*}
			C_n = \langle \Psi_n(z),z^n\rangle_{\lambda} = \| \Psi_n(z)\|^2_{\lambda}.
		\end{align*}
		Similarly, for $0 \leq k \leq n-1$, we get
		\begin{align*}
			C_k = m^{(\mu_1)}_{n-k} + \sum_{j=1}^{n} \frac{\Psi_n^{(n-j)}(0)}{(n-j)!} \overline{m^{(\mu_1)}_{k+j-n}} \quad .
		\end{align*}
		Next we will show that  $\|\Psi_n(z)\|_{L^2(d\mu_1)} <1+K_1n^2$.
		By the minimal norm property, we have $\|\Psi_n(z)\|^2_{\lambda} \leq \|\Phi_n(z; d\mu_1)\|_{\lambda}^2.$ This  implies
	
		\begin{align*}
			\|\Psi_n(z)\|^2_{L^2(d\mu_1)}	\leq \|\Phi_n(z;d\mu_1)\|^2_{L^2(d\mu_1)}+\lambda \| \Phi_n^{\prime}(z;d\mu_1)\|^2_{L^2(d\mu_2)}.
		\end{align*}
		Again, by the minimal norm propertly and norm equivalance between $\|.\|_{L^2(d\mu_1)}$ and $ \|.\|_{L^2(d\mu_2)}$, we have $\|\Phi_n(z;d\mu_1)\|^2_{L^2(d\mu_1)}\leq 1$, and $\|\Phi_n^{\prime}(z;d\mu_1)\|^2_{L^2(d\mu_2)} \leq M \|\Phi_n^{\prime}(z;d\mu_1)\|^2_{L^2(d\mu_1)}$ for some $M>0$. Now, again applying Bernstein inequality, in the last inequality, we get
		\begin{align*}
			\|\Phi_n^{\prime}(z;d\mu_1)\|^2_{L^2(d\mu_2)} \leq MLn^2 \|\Phi_n(z;d\mu_1)\|^2_{L^2(d\mu_1)}\leq MLn^2,
		\end{align*}
		for some $L>0$. So, we get
		\begin{align*}
			\|\Psi_n(z;d\mu_1)\|^2_{L^2(d\mu_1)}\leq 1+K_1 n^2, \quad \text{where} \quad K_1= ML\lambda.
		\end{align*}
		Similarly,
		\begin{align*}
			\|\Psi_n(z)\|^2_{L^2(d\mu_2)} \leq \max\{\tilde{K_2}, K_1\tilde{K_2}\}(1+n^2)
		\end{align*}
		where $\tilde{K_2}$ is the norm equivalent constant and
		\begin{align*}
			\|\Psi_n(z)\|^2_{\lambda} \leq \max\{1, K_1\}(1+n^2).
		\end{align*}
		If we write $\Psi_n(z)= \sum_{j=0}^{n} a_{n,j} z^j$, then comparing with the above, we get $ a_{n,0}=\Psi_n(0)$, $a_{n,n}=1$, $a_{n,n-1}= \frac{\Psi_n^{(n-1)}(0)}{(n-1)!}$,\ldots $a_{n,j}=\frac{\Psi_n^{(n-j)}(0)}{(n-j)!}.$ Then for $j=1,\ldots n$, we have
		\begin{align*}
			\left|a_{n,j}\right|= \left|\frac{\langle \Psi_n(z), z^j \rangle_{\lambda}}{\langle z^j , z^j \rangle_{\lambda}} \right| \leq \frac{\|\Psi_n(z)\|_{\lambda}\|z^j\|_{\lambda}}{\|z^j\|^2_{\lambda}}\leq \|\Psi_n(z)\|_{\lambda}\leq \max\{1, \lambda M L\}(1+n^2).
		\end{align*}
		The above inequality implies
		\begin{align*}
			\max_{j=1,\ldots,n} \left|a_{n,j}\right| = 	\max_{j=1,\ldots,n} \left|\frac{\Psi_n^{(n-j)}(0)} {(n-j)!}\right| \leq \tilde{K}(1+n^2), \quad \text{where}\quad \tilde{K} = \max\{ 1, \lambda M L\}.
		\end{align*}
		Since
		\begin{align*}
			C_{-k} = m^{(\mu_1)}_{n+k} +\sum_{j=1}^{n} \frac{\Psi^{(n-j)}_n(0)}{(n-j)!}m_{n+k-j}^{(\mu_1)}, \quad \text{where} \quad k \geq 1,
		\end{align*}
		we can write
		\begin{align*}
			\left| C_{-k}\right| \leq (n+1)  \max\{ 1, \tilde{K}(1+n^2)\}\max_{j=0,1,\ldots,n} \left|m_{n+k-j}^{(\mu_1)}\right|.
		\end{align*}
		This gives
		\begin{align*}
			\limsup_k \sqrt[k]{\left| C_{-k}\right|} \leq \limsup_k \sqrt[k]{(n+1)  \max\{ 1, \tilde{K}(1+n^2)\}\max_{j=0,1,\ldots,n} \left|m_{n+k-j}^{(\mu_1)}\right|} .
		\end{align*}
		
	\noindent	\textbf{Claim $1$: }$\displaystyle \limsup_k \sqrt[k]{(n+1)  \max\{ 1, \tilde{K}(1+n^2)\}\max_{j=0,1,\ldots,n} \left|m_{n+k-j}^{(\mu_1)}\right|} = \frac{1}{\rho}$. \newline
		Note that, to prove the claim, it is enough to show that if $\displaystyle \limsup_k \sqrt[k]{\left| m_k^{(\mu_1)}\right|}= \frac{1}{\rho}$, then $\displaystyle \limsup_k \sqrt[k]{\max_{j=0,1,\ldots,n} \left|m_{n+k-j}^{(\mu_1)}\right|}=\frac{1}{\rho}.$ By the definition of $\limsup$, we have, for any $\epsilon >0$ there exists $K_{\epsilon}$ such that for all $m\geq K_{\epsilon}$,
		\begin{align*}
			\left|m_m^{(\mu_1)}\right|^{1/m} \leq \frac{1}{\rho}+\epsilon.
		\end{align*}
		Let $M_k = \max_{j=0,1,\ldots,n} \left| m_{k+n-j}^{(\mu_1)}\right|$. Since $n$ and $j$ are fixed, for large $k$, and for all indices $s= k+n-j \geq N_{\epsilon}$, we can write
		\begin{align*}
			\left| m^{(\mu_1)}_{k+n-j}\right|^{\frac{1}{k+n-j}} \leq \frac{1}{\rho}+\epsilon.
		\end{align*}
		Now,
		\begin{align*}
			\left| m^{(\mu_1)}_{k+n-j}\right|^{\frac{1}{k}} = \left(\left| m^{(\mu_1)}_{k+n-j}\right|^{\frac{1}{k+n-j}} \right)^{\frac{k+n-j}{k}}\leq \left(\frac{1}{\rho}+\epsilon \right)^{1+\frac{n-j}{k}}.
		\end{align*}
		Hence,
		\begin{align*}
			M_k^{1/k}=\left( \max_{j=0,1,\ldots,n} \left| m_{k+n-j}\right|\right)^{1/k} \leq \left(\frac{1}{\rho}+\epsilon \right)^{1+\frac{n-j}{k}},
		\end{align*}
		and the above inequality implies
		\begin{align*}
			\limsup_{k \to \infty}M_k^{1/k} \leq \frac{1}{\rho} +\epsilon.
		\end{align*}
		Since $\epsilon >0$, we get $ \displaystyle \limsup_{k \to \infty} M_k^{1/k} \leq \frac{1}{\rho} $. That is, $\displaystyle  \limsup_{k \to \infty}\left( \max_{j=0,1,\ldots,n} \left| m_{k+n-j}\right|\right)^{1/k} \leq \frac{1}{\rho}$.\newline
		Moreover, $\displaystyle \limsup_k \sqrt[k]{\left| m_k^{(\mu_1)}\right|}= \frac{1}{\rho}$ implies for any $\epsilon>0$ there exists infinitely many $m$ such that $$\left|m_m^{(\mu_1)}\right|^{1/m} \geq \frac{1}{\rho}-\epsilon.$$ Let $m=k+n-j$ for $j=0,1,\ldots,n$. Since $m$ is chosen very large, $m\to \infty$ implies  $k \to \infty$. Now from the  above argument, we get
		\begin{align*}
			\left|m^{(\mu_1)}_{k+n-j}\right| \geq \left(\frac{1}{\rho}-\epsilon\right)^m, \quad \text{for} \quad m=k+n-j.
		\end{align*}
		Therefore,
		\begin{align*}
			M_k^{1/k}= \left|m^{\mu_1}_{k+n-j}\right|^{1/k}\geq \left( \frac{1}{\rho}-\epsilon\right)^{m/k}.
		\end{align*}
		This implies
		\begin{align*}
			\limsup_{k \to \infty} M_k^{1/k} \geq \frac{1}{\rho}- \epsilon,
		\end{align*}
		i.e., $\displaystyle \limsup_{k \to \infty} M_k^{1/k} \geq \frac{1}{\rho}$. Hence, Claim $1$ is proved.\newline
		Since,
		\begin{align*}
			C_k =	\overline{m_{k-n}^{(\mu_1)}}+ \sum_{j=1}^{n}\frac{\Psi_n^{(n-j)}(0)}{(n-j)!} \overline{m_{j+k-n}^{(\mu_1)}}
		\end{align*}
		for $k \geq n$,	we have
		\begin{align*}
			\left|C_k\right| \leq (n+1) \max\{ 1, \tilde{K}(1+n^2)\} \max_{j=0,1,\ldots,n}\left|\overline{m^{(\mu_1)}_{k+j-n}}\right|.
		\end{align*}

	\begin{align*}
	\textbf{Claim $2:$}	\quad \limsup_{k} \sqrt[k]{|C_k|}\leq	\limsup_{k} \sqrt[k]{(n+1)\max\{1,\tilde{K}(1+n^2)\} \max_{j=0,1,\ldots,n}	\left|\overline{m_{k+j-n}^{(\mu_1)}}\right|}= \frac{1}{\rho}.
	\end{align*}
	\noindent 	To prove Claim $2$, it is enough to prove that, if $\displaystyle \limsup_k \sqrt[k]{\left| m_k^{(\mu_1)}\right|}= \frac{1}{\rho}$, then
		\begin{align*}
				\limsup_k \sqrt[k]{\max_{j=0,1,\ldots,n} \left|m_{k+j-n}^{(\mu_1)}\right|}=\frac{1}{\rho}.
		\end{align*}
	 Proceeding analogous to the  previous argument, since  $\displaystyle \limsup_k \sqrt[k]{\left| m_k^{(\mu_1)}\right|}= \frac{1}{\rho}$, then for every $\epsilon >0$, there exist $N_{\epsilon_1}$ such that, for every $s \geq N_{\epsilon_1}$, we have
		\begin{align*}
			\left|m_s^{(\mu_1)}\right|^{1/s} \leq \frac{1}{\rho}+ \epsilon_1.
		\end{align*}
		Let $M_k= \max_{j=0,1,\ldots,n} \left| m_{k+j-n}^{(\mu_1)}\right|$. Since $n$ and $j$ are fixed, for large k, and all indices  $s=k+j-n \geq N_{\epsilon_1}$, we can write
		\begin{align*}
			\left| m^{(\mu_1)}_{k+j-n}\right|^{\frac{1}{k+j-n}} \leq \frac{1}{\rho}+\epsilon_1.
		\end{align*}
		Again, the above inequality implies
		\begin{align*}
			\left| m^{(\mu_1)}_{k+j-n}\right|^{\frac{1}{k}} = \left(\left| m^{(\mu_1)}_{k+j-n}\right|^{\frac{1}{k+j-n}} \right)^{\frac{k+j-n}{k}}\leq \left(\frac{1}{\rho}+\epsilon_1 \right)^{1+\frac{j-n}{k}}.
		\end{align*}
		Therefore,
		\begin{align*}
			M_k^{1/k}= \left(\max_{j=0,1,\ldots,n} \left| m_{k+j-n}^{(\mu_1)}\right|\right)^{1/k} \leq \left(\frac{1}{\rho}+\epsilon_1\right)^{1+\frac{j-n}{k}}.
		\end{align*}
		Hence, $ \displaystyle \limsup_{k \to \infty} M_k^{1/k} \leq \frac{1}{\rho}+\epsilon_1$. Since $\epsilon_1>0$ is arbitrary, we have  $ \displaystyle \limsup_{k \to \infty} M_k^{1/k} \leq \frac{1}{\rho}$. \newline
		Again, $\displaystyle \limsup_k \sqrt[k]{\left| m_k^{(\mu_1)}\right|}= \frac{1}{\rho}$ implies there exists a subsequence $\left\{s_m\right\} \to \infty$ such that
		\begin{align*}
			\left| m_{s_m}^{(\mu_1)}\right|^{1/s_m} \geq \frac{1}{\rho}-\epsilon_1.
		\end{align*}
		Now, if we  set $s_m = k_m +j_m -n$ with $j_m \in \{ 0,1,\ldots ,n \}$, then $\left\{k_m\right\} \to \infty$, as $\left\{s_m\right\} \to \infty$. Hence, we get
		\begin{align*}
			\left| m^{(\mu_1)}_{k_m+j_m-n}\right|^{1/k_m}= \left| m^{(\mu_1)}_{s_m}\right|^{1/k_m} = \left(\left| m_{s_m}\right|^{1/s_m}\right)^{s_m/k_m}
		\end{align*}
		which leads to
		\begin{align*}
			\left|m^{(\mu_1)}_{k_m+j_m-n}\right|^{1/k_m} \geq \left(\frac{1}{\rho}-\epsilon_{1}\right)^{1+\frac{j_m -n}{k_m}}.
		\end{align*}
		This  implies
		\begin{align*}
			\left(\max_{j=0,1,\ldots,n}\left| m^{(\mu_1)}_{k_m+j_m-n}\right|\right)^{1/k_m}\geq \left| m^{(\mu_1)}_{k_m+j_m-n}\right|^{1/k_m} \geq \left(\frac{1}{\rho}-\epsilon_{1}\right)^{1+\frac{j_m-n}{k_m}}.
		\end{align*}
		Now taking $k_m \to \infty$ and $\epsilon_1 \to 0$, we get
		\begin{align*}
			\limsup_{k \to \infty}\left(\max_{j=0,1,\ldots,n}\left| m^{(\mu_1)}_{k+j-n}\right|\right)^{1/k} \geq \frac{1}{\rho}.
		\end{align*}
		Hence, Claim $2$ is proved.  Similarly, for $0 \leq k \leq n-1,$ we have

		\begin{align*}
			C_k = m^{(\mu_1)}_{n-k} + \sum_{j=1}^{n} \frac{\Psi_n^{(n-j)}(0)}{(n-j)!} \overline{m^{(\mu_1)}_{k+j-n}}.
		\end{align*}
		So, $\left|C_k\right| \leq (n+1) \max\{ 1, \tilde{K}(1+n^2)\} \max_{j=0,1,\ldots, n}. \left|m^{(\mu_1)}_{k+j-n}\right| .$ \vspace{0.2 cm }
			\begin{align*}
			\textbf{Claim $3:$}	\quad 	\limsup_{k} \sqrt[k]{|C_k|}
			\leq \limsup_{k \to \infty} \sqrt[k]{(n+1)  \max\{ 1, \tilde{K}(1+n^2)\}\max_{j=0,1,\ldots,n} \left|m_{k+j-n}^{(\mu_1)}\right|} =\frac{1}{\rho}.
		\end{align*}
		\noindent 	To prove Claim $3$, it is enough to prove that if $\displaystyle \limsup_{k \to \infty} \sqrt[k]{\left| m_k^{(\mu_1)}\right|}= \frac{1}{\rho}$, then
		\begin{align*}
			\limsup_{k \to \infty} \sqrt[k]{\max_{j=0,1,\ldots,n} \left|m_{k+j-n}^{(\mu_1)}\right|}=\frac{1}{\rho}, \qquad \text{where} \qquad 0\leq k \leq n-1.
		\end{align*}\newline
		Note that, for $0 \leq k \leq n-1,$ some indices in the set $\{ k-n, \ldots, k\}$ are negative. Since $\left\{ m^{(\mu_1)}_{l}\right\}$ is only defined for $l \geq 0$, we define
		$$
		\tilde{m}_l^{(\mu_1)}=\begin{cases}
			m^{(\mu_1)}_{l} & \text{if} \quad l \geq 0,\\
			0, & \text{if} \quad l<0.
		\end{cases}
		$$
		Now, define $\tilde{M}_k := \max_{j=0,1,\ldots n} \left|\tilde{m}_{k+j-n}^{(\mu_1)}\right|$. Note that, $\tilde{M}_k = M_k$, for $0\leq k \leq n-1$, and this definition just inserts zeros where the index is negative and for $k \geq n$, all indices $k+j-n \geq 0$. Thus $ \{\tilde{M}_k\}$ and $\{M_k\}$ only differs by  finitely many terms. So, they both have the same $\limsup$. By Claim $2$, we can conclude that \vspace{0.2 cm}
		\begin{align*}
			\limsup_{k \to \infty} \sqrt[k]{\max_{j=0,1,\ldots,n} \left|m_{k+j-n}^{(\mu_1)}\right|}=\frac{1}{\rho} \quad \text{for} \quad 0\leq k \leq n-1.
		\end{align*}
		Hence, the claim $3$ is  proved. Thus, $H(z) \in \mathscr{H}(A_{\rho}).$ \vspace{0.3 cm}\newline
		To show $ H \in L^2\left(d\mu_2\right),$  note that, by \eqref{boundedness of the Radon-Nikodym derivatives of the measures},  $\|.\|_{L^2(d\mu_2)}$ and $\|.\|_{L^2(\mathbb{T})}$ are equivalent. So, it is enough to show that $H(z) \in L^2\left(\mathbb{T}\right)$. That is, we need to show that $\{C_{-k}\}_{k=1}^{\infty}$, $\{C_k\}_{k=0}^{n-1}$ and $\{C_k\}_{k=n}^{\infty}$ $\in l^2$.
		Since
		\begin{align*}
			C_{-k} = m^{(\mu_1)}_{n+k} +\sum_{j=1}^{n} \frac{\Psi^{(n-j)}_n(0)}{(n-j)!}m_{n+k-j}^{(\mu_1)}, \quad \text{where} \quad k \geq 1,
		\end{align*}
		we have
		\begin{align*}
			\left|C_{-k}\right| \leq \left( \left|m^{(\mu_1)}_{n+k} \right| + \sum_{j=1}^{n}\left| \frac{\Psi^{(n-j)}_n(0)}{(n-j)!}m_{n+k-j}^{(\mu_1)}\ \right|\right).
		\end{align*}
		This  implies
		\begin{align*}
			\left|C_{-k}\right| ^2 \leq 2\left| m^{(\mu_1)}_{n+k}\right|^2 + 2 \| \Psi_n(z)\|^2_{\frac{dz}{2\pi\iota z}}\left(\left|m^{(\mu_1)}_{n+k-1}\right|^2+\left|m^{(\mu_1)}_{n+k-2}\right|^2+\ldots + \left|m_k^{(\mu_1)}\right|^2\right).
		\end{align*}
	
	\noindent 	This leads to the fact that
		\begin{align*}
			\sum_{k=1}^{\infty}	\left|C_{-k}\right| ^2 \leq 2\sum_{k=1}^{\infty}\left|m^{(\mu_1)}_{n+k}\right|^2+2  \| \Psi_n(z)\|^2_{\frac{dz}{2\pi\iota z}}	\sum_{k=1}^{\infty}	\left( \left|m_k^{(\mu_1)}\right|^2 +\left|m_{k+1}^{(\mu_1)}\right|^2+\dots+ \left|m_{k+n-1}^{(\mu_1)}\right| ^2\right).
		\end{align*}
		Clearly,
		\begin{align*}
			\sum_{k=1}^{\infty}	\left(\left|m_k^{(\mu_1)}\right|^2+\left|m_{k+1}^{(\mu_1)}\right|^2+\dots+ \left|m_{k+n-1}^{(\mu_1)}\right| ^2\right)\leq  (n+1)\sum_{k=1}^{\infty} \left|m_{k}^{(\mu_1)}\right|^2.
		\end{align*}
		Since $\displaystyle \limsup_{k \to \infty} \left| m_k^{(\mu_1)}\right|^{1/k}= \frac{1}{\rho}<1$,  there exist $\frac{1}{\rho}<r<1$, such that

		\begin{align*}
			\left|m_k^{(\mu_1)}\right|^{1/k}<r \quad \text{for all } \quad k \geq N.
		\end{align*}
		Hence,  we get
	
		\begin{align*}
			\sum_{k=1}^{\infty} \left|m_{k}^{(\mu_1)}\right|^2 \leq \sum_{k=1}^{N-1}\left|m_{k}^{(\mu_1)}\right|^2+ \sum_{K=N}^{\infty} r^{2k} <\infty.
		\end{align*}
		This clearly exihibits $\{C_{-k}\}_{k=1}^{\infty} \in l^2$. In similar lines we can show that $\{C_k\}_{k=0}^{n-1}$ and $\{C_k\}_{k=n}^{\infty}$ are also belong to $l^2$.
	\end{proof}
		\begin{remark}
		
The sequence of Sobolev orthogonal polynomials $\{ \Psi_n(z)\}_{n\geq 0}$ is complete in $(HS^2_{w_2}(\mathbb{D}), \|.\|_{\lambda})$. That is \vspace{0.2cm }
	\begin{align*}
		\overline{\text{Span} \{\Psi_n(z) : n \geq 0\}}^{\|.\|_{\lambda}}= HS^2_{w_2}(\mathbb{D}).	
	\end{align*}
	
	\noindent This can also be seen by applying the Gram–Schmidt process, which shows that, for every $n \geq 0$ $\text{Span}\{ \Psi_0,\Psi_1,\ldots, \Psi_n\} = \text{Span}\{ 1,z,\ldots, z^n\}$.  Hence, we have \vspace{0.2cm}
		\begin{align}\label{taking union over all n-degree polynomials}
			\cup_{n \geq 0}\text{Span}\{ \Psi_0,\Psi_1,\ldots, \Psi_n\} = \mathcal{P}.
		\end{align}\vspace{0.2cm}
		Taking norm closure on the both side of \eqref{taking union over all n-degree polynomials} with respect to the norm $\|.\|_{\lambda}$, and using Remark \ref{equivalance of  norm and denseness of the nalytic polynomials}, we get the completeness.
	\end{remark}
\noindent 	As a converse to Theorem \ref{Main Theorem Differential equation }  we can state  the following result as a theorem without proof.
	\begin{theorem}
		Consider the linear differential equation $\mathscr{L}(f)(z)=H(z)$, with
		\begin{align*}
			H(z)=\sum_{k<0} C_k z^k +\sum_{k=0}^{n-1} C_k z^k + \sum_{k\geq n } C_k z^k,
		\end{align*}
		where
		\begin{align*}
			\int_{|z|=1} \mathscr{L}(f)(z) \overline{z}^j w_2(z)\frac{dz}{2\pi \iota z}=0, \quad \text{for} \quad  j=0,1,\ldots, n-1.
		\end{align*}
		Let $P_n(z)$ be a monic polynomial of degree $n$, and  $P_n(z)$ satisfies $\mathscr{L}(P_n)(z)=H(z),$ then the coefficients are given by
		 $$
		C_k=\begin{cases}
			 \langle  P_n(z), z^{-k}\rangle_{\lambda},  & \text{for} \quad k \geq 1,\\[10pt]
			\langle  P_n(z), z^{k}\rangle_{\lambda}, & \text{for} \quad k\geq 0
		\end{cases}
		$$
		 and $P_n(z)= \Psi_n(z)$.
	\end{theorem}

				%%%%%%%%%%%%%%%%%%%%%%%%%%%%%%%%%%%%%%%%%%%
				%%%%%%%%%%%%%%%%%%%%%%%%%%%%%%%%%%%%%%%%%%%
\section{Explicit solutions and consequences}
				  \noindent	As an application, in this section, we employ the Sobolev orthogonal polynomials $\Psi_n(z)$ to derive explicit solutions of a class of linear differential equations.
				\begin{theorem}\label{solution of the certain types of diff eqn using sobolev poly}
					Let $H(z)= \sum_{j \in \mathbb{Z}} \hat{H}(j) z^{j} \in L^2\left(d\mu_2\right)$, and let us consider the linear differential equation
					\begin{equation}\label{differential eqn on the unit circle}
						\mathscr{L}(y)(z)= H(z) \quad \text{for}\quad z \in \mathbb{T} = \left\{z: \left|z \right|=1\right\}.
					\end{equation}
					Let $\{\Psi_n(z)\}_{n\geq 0}$ be the sequence of monic monic orthogonal polynomial with respect to the inner product  \eqref{Sobolev inner product with restrictive conditions on the measure}, and satisfies
					\begin{align}\label{boundedness of kernel}
						\sup_{z\in \mathbb{T}} \sum_{n=0}^{\infty} \frac{\left| \Psi_n(z)\right|^2}{\| \Psi_n(z)\|^2_{\lambda}} = C_0 < +\infty.
					\end{align}
					Then there exists $ f \in HS^2_{w_2}(\mathbb{D})$, $f(z)= \sum_{k=0}^{\infty}a_k \Psi_k(z)$ such that $	\mathscr{L}(f)(z)= H(z) $ a.e in $\mathbb{T}$ if, and only if, the following relation hold:
					\begin{align}\label{coefficient of the sobolev expansion}
						a_n= \frac{1}{\| \Psi_n(z)\|^2_{\lambda}} \sum_{i=0}^{n}\overline{\frac{\Psi_n^{(n-i)}(0)}{(n-i)!}} \left(\sum_{j \in \mathbb{Z}} \hat{H}(j)\hat{w_2}(i+j-n)\right).
					\end{align}
				\end{theorem}
				\begin{proof}
					$\left(\Rightarrow \right)$	Since $ H(z)= \sum_{j \in \mathbb{Z}} \hat{H}(j) z^{j} \in L^2\left(d\mu_2\right)$
					
					\[
					\begin{aligned}
					\displaystyle	\langle H(z), \Psi_n(z)\rangle_{L^2(d\mu_2)} =\langle \mathscr{L}\left(f(z)\right), \Phi_n(z)\rangle_{L^2(d\mu_2)}= \langle f(z), \Psi_n(z)\rangle_{\lambda} = a_n \|\Psi_n(z)\|^2_{\lambda}.
					\end{aligned}
					\]
			Note that,
					\newline
					$
					\displaystyle
					\left \langle H(z), \Psi_n(z)\right \rangle_{L^2(d\mu_2)}
					$
					\begin{align*}
						&=\left \langle \sum_{j \in \mathbb{Z}}\hat{H}(j) z^{j}, z^n+ \sum_{i=1}^{n} \frac{\Psi_n^{(n-i)}(0)}{(n-i)!}z^{n-i}\right\rangle_{L^2(d\mu_2)}\\&=\left \langle \sum_{j \in \mathbb{Z}}\hat{H}(j) z^{j}, z^n \right \rangle_{L^2(d\mu_2)}+\left \langle \sum_{j \in \mathbb{Z}}\hat{H}(j) z^{j},\sum_{i=1}^{n} \frac{\Psi_n^{(n-i)}(0)}{(n-i)!}z^{n-i}\right\rangle_{L^2(d\mu_2)}\\&= \sum_{j \in \mathbb{Z}} \hat{H}(j) \langle z^{j}, z^n\rangle_{L^2(d\mu_2)}+\sum_{j \in \mathbb{Z}} \hat{H}(j)	\left \langle z^j , \sum_{i=1}^{n} \frac{\Psi_n^{(n-i)}(0)}{(n-i)!}z^{n-i} \right \rangle_{L^2(d\mu_2)} \\&=\sum_{j \in \mathbb{Z}} \hat{H}(j) \langle w_2(z), z^{n-j}\rangle_{L^2(\mathbb{T})} +\sum_{j \in \mathbb{Z}} \hat{H}(j)	 \sum_{i=1}^{n} \overline{\frac{\Psi_n^{(n-i)}(0)}{(n-i)!}} \langle z^j, z^{n-i} \rangle_{L^2(d\mu_2)}\\&=  \sum_{j \in \mathbb{Z}} \hat{H}(j) \hat{w_2}(j-n)+\sum_{j \in \mathbb{Z}} \hat{H}(j)	 \sum_{i=1}^{n} \overline{\frac{\Psi_n^{(n-i)}(0)}{(n-i)!}} \langle w_2(z), z^{n-j-i}\rangle_{L^2(\mathbb{T})}\\&=\sum_{j \in \mathbb{Z}} \hat{H}(j)\left(\sum_{i=0}^{n}\overline{\frac{\Psi_n^{(n-i)}(0)}{(n-i)!}} \hat{w_2}(i+j-n) \right) = \sum_{i=0}^{n}\overline{\frac{\Psi_n^{(n-i)}(0)}{(n-i)!}} \left(\sum_{j \in \mathbb{Z}} \hat{H}(j)\hat{w_2}(i+j-n)\right).
					\end{align*}
		Therefore,
					\begin{align*}
						a_n\| \Psi_n(z)\|^2_{\lambda}= \sum_{i=0}^{n}\overline{\frac{\Psi_n^{(n-i)}(0)}{(n-i)!}} \left(\sum_{j \in \mathbb{Z}} \hat{H}(j)\hat{w_2}(i+j-n)\right).
					\end{align*}
					From the above, we can write
					\begin{align*}
						a_n= \frac{1}{\| \Psi_n(z)\|^2_{\lambda}} \sum_{i=0}^{n}\overline{\frac{\Psi_n^{(n-i)}(0)}{(n-i)!}} \left(\sum_{j \in \mathbb{Z}} \hat{H}(j)\hat{w_2}(i+j-n)\right).
					\end{align*}
					$\left(\Leftarrow\right)$ Now, let us  define $f(z)= \sum_{n=0}^{\infty} a_n \Psi_n(z)$, with $a_n$ given by \eqref{coefficient of the sobolev expansion}, that is, $a_n = \frac{\langle f(z), \Psi_n(z) \rangle_{\lambda}}{\|\Psi_n(z)\|^2_{\lambda}}$. Note that,
					\begin{align*}
						\langle f(z), \Psi_n(z)\rangle_{\lambda}= \langle  \mathscr{L}(f(z)), \Psi_n(z) \rangle_{L^2(d\mu_2)}= \langle H(z), \Psi_n(z) \rangle_{L^2(d\mu_2)}.
					\end{align*}
					Clearly,
					\begin{align*}
						\left| a_n\right|= \left|\frac{\langle H(z), \Psi_n(z) \rangle_{L^2(d\mu_2})}{\|\Psi_n(z)\|^2_{\lambda}} \right|.
					\end{align*}
					Since
					\begin{align*}
						\left| \langle H(z), \Psi_n(z) \rangle_{L^2(d\mu_2)} \right|^2 \leq \left(\int_{\mathbb{T}} \left|H(z)\right|^2 w_2(z) \frac{dz}{2 \pi \iota z}\right) \left(\int_{\mathbb{T}} \left| \Psi_n(z)\right|^2 w_2(z) \frac{dz}{2 \pi \iota z }\right),
					\end{align*}
					the above inequality implies
					\begin{align*}
						\left|a_n\right|^2 \leq \frac{\|H(z)\|^2_{L^2(d\mu_2)} \|\Psi_n(z)\|^2_{L^2(d\mu_2)}}{\|\Psi_n(z)\|^4_{\lambda}}.
					\end{align*}
					Further,
					\begin{align*}
						\|f\|^2_{\lambda}&= \sum_{n=0}^{\infty}\left|a_n\right|^2 \|\Psi_n(z)\|^2_{\lambda} \leq
						\sum_{n=0}^{\infty} \frac{\|H(z)\|^2_{L^2(d\mu_2)}\|\Psi_n(z)\|^2_{L^2(d\mu_2)}}{\|\Psi_n(z)\|^2_{\lambda}}\\&\leq \sum_{n=0}^{\infty} \|H(z)\|^2_{L^2(d\mu_2)} \left( \frac{1}{\|\Psi_n(z)\|^2_{\lambda}}\int_{\mathbb{T}} \left|\Psi_n(z) \right|^2 w_2(z) \frac{dz}{2 \pi \iota z}\right)\\&\leq\|H(z)\|^2_{L^2(d\mu_2)} \sup_{z\in \mathbb{T}} \sum_{n=0}^{\infty} \frac{\left|\Psi_n(z)\right|^2}{\|\Psi_n(z)\|^2_{\lambda}} \int_{\mathbb{T}} w_2(z) \frac{dz}{2 \pi \iota z}.
					\end{align*}
					By the assumption $\displaystyle \sup_{z\in \mathbb{T}} \sum_{n=0}^{\infty} \frac{\left|\Psi_n(z)\right|^2}{\|\Psi_n(z)\|^2_{\lambda}}< \infty$, we have  $ f \in HS^2_{w_2}(\mathbb{D})$. Again, as $f ^{\prime} \in H_{w_2}^2(\mathbb{D})$, this implies $f^{\prime} \in H^2(\mathbb{D})$. So $f^{\prime}$ exists a.e on $\mathbb{T}$, and by similar argument $f$ also exist a.e on $\mathbb{T}$.  Since $f^{\prime} \in H_{w_2}^2(\mathbb{D})$ is analytic in $\mathbb{D}$, and so its derivative $f^{\prime \prime}$ exists as an analytic function on $\mathbb{D}$.  Note that,
					\begin{align*}
						\langle \mathscr{L}(f)(z)-H(z), \Psi_n(z)\rangle_{L^2(d\mu_2)}= \langle \mathscr{L}(f)(z), \Psi_n(z)\rangle_{L^2(d\mu_2)}- \langle  H(z), \Psi_n(z)\rangle_{L^2(d\mu_2)}= 0.
					\end{align*}
					This gives $$ \mathscr{L}(f)(z) = H(z) \quad \text{on} \quad \mathbb{T}.$$	
					Infact, $\mathscr{L}(f)(z) = H(z)$ in $\mathbb{D}\setminus \{0\}$, i.e,
					$$z^2f^{\prime\prime}(z)= \frac{H(z)}{\lambda}-\left[z+z^2\frac{w_2^{\prime}(z)}{w_2(z)}\right]f^{\prime}(z)- \frac{1}{\lambda} \frac{G_{\mu_1}(z)}{w_2(z)}f(z)$$
					and since the right hand side is a combination of $H(z) \in L^2(d\mu_2)$ and almost everywhere boundary values of $f$ and $f^{\prime}$ and bounded function $G_{\mu_1},$ the right hand side is defined a.e on $\mathbb{T}$.  Finally  $z^2 f^{\prime \prime}(z)$ is defined a.e $L^2(d\mu_2)$ on $\mathbb{T}$, and therefore $\mathscr{L}(f)(z)= H(z)$ a.e in $\mathbb{T}$.
				\end{proof}
				\noindent 	The following observation is immidiate.
				\begin{remark}
					Condition \eqref{boundedness of kernel} of Theorem \ref{solution of the certain types of diff eqn using sobolev poly} aligns with our requirement. To see this, 	first we will show that the inclusion map from $(HS^2_{w_2}(\mathbb{D}), \|.\|_{\lambda})$ to $\left(H^{\infty}(\mathbb{D}), \|.\|_{\infty}\right)$ is continuous. By Remark $2.7$, it is enough to prove  for $f \in \left(HS^2(D) , \|.\|_{HS^2(\mathbb{D})}\right)$
					\begin{equation*}
						\sup_{z \in \mathbb{D}} |f(z)| \leq C \|f\|_{HS^2(\mathbb{D})} .
					\end{equation*}
					For $|z|=r<1$, note that
					\begin{align*}
						|f(z)|\leq\sum_{n=0}^{\infty} |a_n| r^n\leq   \left( \sum_{n=0}^{\infty} \frac{1}{1+n^2}\right)^{1/2}\left(\sum_{n=0}^{\infty} (1+n^2)|a_n|^2\right)^{1/2}\leq C \|f\|_{HS^2(\mathbb{D})}.
					\end{align*}
					Hence, the Taylor series of \(f\) converges absolutely and uniformly on $\overline{\mathbb D}$ and
				\begin{equation}\label{continuitity of the inclusion between space of bounded analytic functions and hardy sobolev space}
						\sup_{z \in \mathbb{T}} |f(z)| \leq C \|f\|_{HS^2(\mathbb{D})} .
					\end{equation}
					Finally, using \eqref{continuitity of the inclusion between space of bounded analytic functions and hardy sobolev space} and the norm equivalance between $\| \|_{HS^2\left(\mathbb{D}\right)}$ and $\| \|_{\lambda}$, we have
					\begin{equation}\label{inclusion map is continuous}
						\sup_{z \in \mathbb{T}} |f(z)| \leq C^{\prime} \|f\|_{\lambda} .
					\end{equation}
					By Reisz representation theorem,  $\exists  K_z$  such that  $f(z)= \langle f,K_z\rangle_{\lambda}$. Using that, we get
					\begin{align*}
						|f(z)|=|\langle f,K_z\rangle_{\lambda}| \leq \|f\|_{\lambda} \|K_z\|_{\lambda}.
					\end{align*}
					Now, $\|f\|_{\lambda} \leq 1$ implies $|f(z)| \leq \|K_z\|_{\lambda}$. That is, $\sup_{\|f\|_{\lambda}\leq 1} |f(z)|^2 \leq \|K_z\|^2_{\lambda}.$ \newline
					\noindent For $f = \frac{K_z}{\|K_z\|_{\lambda}}$, it is easy to see that $\|f\|_{\lambda} =1$ and
					$f(z)= \|K_z\|^2_{\lambda}$.  This implies
					\begin{equation*}
						\sup_{\|f\|_{\lambda}\leq 1} |f(z)|^2 = \|K_z\|^2.
					\end{equation*}
					By Parseval's, we have
					\begin{equation*}
						\|K_z\|^2_{\lambda}= \sum_{n=0}^{\infty} \frac{\left| \Psi_n(z)\right|^2}{\| \Psi_n(z)\|^2_{\lambda}} = \sup_{\|f\|_{\lambda}\leq 1} |f(z)|^2 .
					\end{equation*}
					Now,  using $\eqref{inclusion map is continuous}$, we conclude that $\displaystyle \sup_{z\in \mathbb{T}}\sum_{n=0}^{\infty} \frac{\left| \Psi_n(z)\right|^2}{\| \Psi_n(z)\|^2_{\lambda}} <\infty $.
				\end{remark}
			\noindent 	Having established the kernel bound in \eqref{boundedness of kernel}, we now investigate the boundedness of the orthogonal projection operator \(S_N\) from the weighted Hardy–Sobolev space into the space of polynomials equipped with the supremum norm on the unit circle. The following proposition shows that the kernel bound guarantees the boundedness of the projection operator defined below.
				%%%%%%%%%%%%%%%%%%%%%%%%%%%%%%%%
				\begin{proposition}\label{boundedness of the partial sum operator}
					Consider the kernel bound given in \eqref{boundedness of kernel}.
					Then the orthogonal projection opertator $S_N : (HS^2_{w_2}(\mathbb{D}), \|.\|_{\lambda})\rightarrow (\mathcal{P}_N, \|.\|_{L^{\infty}(\mathbb{T})} )$ defined by
						\begin{align*}
							(S_Nf)(z)= \sum_{n=0}^{N}\frac{\langle  f(z), \Psi_n(z)\rangle_{\lambda}}{\| \Psi_n(z)\|^2_{\lambda}}\Psi_n(z)
						\end{align*}
						is a bounded linear map.
					\end{proposition}
					\begin{proof}
						Let $\phi_n(z)= \frac{\Psi_n(z)}{\|\Psi_n(z)\|_{\lambda}}$. Since $\{\phi_n(z)\}_{n\geq 0}$ is the complete orthonormal Sobolev basis and $ f \in HS^2_{w_2}(\mathbb{D})$, using Parseval's identity, we can write
					\begin{align*}
							\big| (S_Nf)(z)\big| &\leq \big( \sum_{n=0}^{N} \big| \langle f(z), \phi_n(z)\rangle\big|^2\big)^{1/2} \big( \sum_{n=0}^{N} \big|\phi_n(z)\big|^2\big)^{1/2}\\&\leq \big( \sum_{n=0}^{\infty} \big| \langle f(z), \phi_n(z)\rangle\big|^2\big)^{1/2} \big( \sum_{n=0}^{\infty} \big|\phi_n(z)\big|^2\big)^{1/2} \leq \sqrt{C_0} \|f(z)\|_{\lambda} .
						\end{align*}
						Now taking supremum over $\mathbb{T}$ in the above expression gives the required  result.
					\end{proof}
				\noindent 	We will now discuss the following result which establishes the fundamental approximation properties of the partial sum operator associated with the Sobolev orthogonal polynomial system $\left\{\Psi_n(z)\right\}_{n\geq 0}$ defined in Proposition \ref{boundedness of the partial sum operator}. It demonstrates the best approximation property and convergence of the partial sums in the Sobolev norm.
					 Furthermore, it describes the convergence of the sequence obtained by applying the operator $\mathscr{L}$ to the partial sums, in terms of the corresponding inner products with functions from the prescribed test space.
					\begin{theorem}
						Let $\{\Psi_n(z)\}_{n\geq 0}$ be the sequence of monic orthogonal polynomials associated with the inner product \eqref{Sobolev inner product with restrictive conditions on the measure}.
					Let $ \mathcal{P}_{N}$=span$\{ \Psi_0(z), \Psi_1(z),\ldots,\Psi_N(z)\}$. Then for $f \in HS^2_{w_2}(\mathbb{D})$, we have
						\begin{itemize}
							\item[\rm (1)] $\|f-S_Nf\|_{\lambda}=\displaystyle \min_{p\in \mathcal{P}_{N}}\|f-p\|_{\lambda}$.
							\item[\rm (2)] $\|f-S_Nf\|_{\lambda} \to 0$ as $N \to \infty$.
							\item[\rm(3)] $\langle\mathscr{L}(S_Nf) ,g\rangle_{L^2(d\mu_2)}\to \langle\mathscr{L}f ,g\rangle_{L^2(d\mu_2)}$ \quad $ \forall g \in HS^2_{w_2}(\mathbb{D})$.
						\end{itemize}
					\end{theorem}
					\begin{proof}
						Let $p \in \mathcal{P}_{N}$. So we can  write $p(z)= \sum_{m=0}^{N} c_m\Psi_m(z)$. We now compute the  inner product \newline
							$
							\displaystyle
								\langle f- S_Nf, p\rangle_{\lambda}
							$
							\begin{align*}
							&= \langle f(z)-\sum_{n=0}^{N} \frac{\langle f(z), \Psi_n(z)\rangle_{\lambda}}{\|\Psi_n(z)\|_{\lambda}} \Psi_n(z) , \sum_{m=0}^{N} c_m \Psi_m(z)\rangle_{\lambda}\\&= \sum_{m=0}^{N} \overline{c}_m \langle f(z), \Psi_m(z) \rangle_{\lambda}- \sum_{m=0}^{N}\overline{c}_m \left\langle \sum_{n=0}^{N}\frac{\langle  f(z), \Psi_n(z)\rangle_{\lambda}}{\| \Psi_n(z)\|^2_{\lambda}}\Psi_n(z), \Psi_m(z)\right\rangle_{\lambda}\\&= \sum_{m=0}^{N} \overline{c}_m \langle f(z), \Psi_m(z) \rangle_{\lambda}- \sum_{m=0}^{N}\overline{c}_m \left(\sum_{n=0}^{N}\frac{\langle  f(z), \Psi_n(z)\rangle_{\lambda}}{\| \Psi_n(z)\|^2_{\lambda}}\langle \Psi_n(z), \Psi_m(z)\rangle_{\lambda}\right)\\&= \sum_{m=0}^{N} \overline{c}_m \langle f(z), \Psi_m(z) \rangle_{\lambda} - \sum_{m=0}^{N} \overline{c}_m \langle f(z), \Psi_m(z) \rangle_{\lambda}=0.
							\end{align*}
							This means $f- S_Nf \perp \mathcal{P}_N $. Since $S_Nf-p \in \mathcal{P}_N$, we have $\langle f- S_Nf, S_Nf-p \rangle_{\lambda}=0$.
							From this,  we can write
							\begin{align*}
								\|f-p\|^2_{\lambda}= \|f-S_nf+S_Nf-p\|^2_{\lambda}= \|f-S_Nf\|^2_{\lambda}+\| S_Nf-p\|^2_{\lambda}\geq \|f-S_Nf\|^2_{\lambda}.
							\end{align*}
							Hence, $\|f-S_Nf\|_{\lambda}=\displaystyle \min_{p\in \mathcal{P}_{N}}\|f-p\|_{\lambda}$. Note that  the equality holds if, and only if, $p=S_Nf$. This proves the first part. For the second part,
							since $\{\Psi_n\}_{n\geq 0}$ is complete in $HS^2_{w_2}(\mathbb{D})$, for $f \in HS^2_{w_2}(\mathbb{D})$, using Parseval's identity we can write
							\begin{equation}\label{(4.5)}
								\sum_{n=0}^{\infty} \frac{\big|\langle  f(z), \Psi_n(z)\rangle_{\lambda}\big|^2}{\| \Psi_n(z)\|^2_{\lambda}}= \|f(z)\|^2_{\lambda}< \infty.
							\end{equation}
							Moreover,
							\begin{equation*}
								\|f(z)-(S_Nf)(z)\|^2_{\lambda}= \sum_{n=N+1}^{\infty} \frac{\big|\langle  f(z), \Psi_n(z)\rangle_{\lambda}\big|^2}{\| \Psi_n(z)\|^2_{\lambda}}.
							\end{equation*}
							From the convergence of  \eqref{(4.5)},  it can be seen that the tail sum, for large N, converges to zero. This gives
							\begin{equation*}
								\|f-S_Nf\|_{\lambda} \to 0 \quad \text{as} \quad N \to \infty.
							\end{equation*}
							 For the third part,  if we take an arbitrary $g \in HS^2_{w_2}(\mathbb{D})$, we have
							\begin{align*}
								\left| \langle f-S_{N}f, g \rangle_{\lambda}\right| \leq \| f-S_{N}f\|_{\lambda} \|g\|_{\lambda}.
							\end{align*}
							Since $g$ is fixed, and $\| f-S_{N}f\|_{\lambda} \to 0$, it follows that $\langle S_Nf ,g  \rangle_{\lambda} \to \langle f, g\rangle_{\lambda}$. It can be easily seen that
							$\langle\mathscr{L}(S_Nf) ,g\rangle_{L^2(d\mu_2)}= \langle S_Nf, g\rangle_{\lambda}$, for every $N$. So, we have
							\begin{align*}
								\langle \mathscr{L}(S_Nf) ,g\rangle_{L^2(d\mu_2)}= \langle S_Nf, g \rangle_{\lambda} \to \langle  f, g\rangle_{\lambda}= \langle \mathscr{L}f, g\rangle_{L^2(d\mu_2)}.
							\end{align*}
				This completes the proof.
					\end{proof}
\section{Examples}
\noindent 	In this section, we will consider applications of Theorem \ref {Main Theorem Differential equation } and Theorem \ref{solution of the certain types of diff eqn using sobolev poly} to specific probability measures on the unit circle.
%%%%%%%%%%%%%%%
\begin{example}
						First we consider the following Sobolev inner product
						\begin{equation*}
							\langle f,g\rangle_{\lambda}= \int_{|z|=1} f(z)\overline{g(z)}\frac{dz}{2\pi\iota z}+\lambda \int_{|z|=1} f^{\prime}(z)\overline{g^{\prime}(z)}\frac{dz}{2\pi\iota z},
						\end{equation*}
						which is known as the Lebesgue- Sobolev inner product in the literature. The corresponding orthogonal polynomial with respect to the above inner product is  $\Phi_n(z)=z^n$, satisfies the differential equation
						\begin{equation*}
							\lambda\left(z^2\Phi_n^{\prime\prime}(z)+z \Phi_n^{\prime}(z)\right)+\Phi_n(z)= (1+\lambda n^2)z^n.
						\end{equation*}
						Now, if we take $H(z)=\sum_{n=0}^{\infty} \hat{H}(n)z^n \in L^2(d\mu_2)$, then by Theorem \ref{solution of the certain types of diff eqn using sobolev poly}, there exists $f \in HS^2_{w_2}(\mathbb{D})$ such that $	\mathscr{L}(f)(z)= H(z) $ a.e in $\mathbb{T}$ and $f$ is given by $f(z)=\sum_{n=0}^{\infty} \frac{\hat{H}(n)}{1+\lambda n^2} z^n.$
\end{example}
%%%%%%%%%%%%%%%
\begin{example}
						For the inner product
						\begin{equation*}
							\langle f,g\rangle_{\lambda}= \int_{|z|=1} f(z)\overline{g(z)} \frac{|z-\beta|^2}{1+|\beta|^2}\frac{dz}{2\pi\iota z}+\lambda \int_{|z|=1} f^{\prime}(z)\overline{g^{\prime}(z)}\frac{dz}{2\pi\iota z}
						\end{equation*}
						where $|\beta| \neq 1$, the corresponding $n$-th Sobolev orthogonal polynomials $\Psi_n(z)$, satisfies the  second order differential equation
						\begin{equation*}
							\lambda\left(z^2\Psi_n^{\prime\prime}(z)+z \Psi_n^{\prime}(z)\right)+\frac{|z-\beta|^2}{1+|\beta|^2}\Psi_n(z)= \frac{\beta}{1+|\beta|^2}\Psi_n(0)z^{-1}+\big(\|\Psi_n(z)\|^2_{\lambda} - \frac{\overline{\beta}}{1+|\beta|^2}z \big)z^n.
						\end{equation*}
						Since $w_2(z)=1$, we have $\hat{w_2}(k) = \delta_{k,0}$. For $H(z) \in L^2(d\mu_2)$, from Theorem \ref{solution of the certain types of diff eqn using sobolev poly}, we can find $f \in  HS^2_{w_2}(\mathbb{D})$, such that $	\mathscr{L}(f)(z)= H(z) $ a.e in $\mathbb{T}$ and $f$ is given by $f(z)= \sum_{k=0}^{\infty}a_k \Psi_k(z),$ where $a_n$'s are given by
						\begin{align*}
							a_n= \frac{1}{\| \Psi_n(z)\|^2_{\lambda}} \sum_{i=0}^{n}\overline{\frac{\Psi_n^{(n-i)}(0)}{(n-i)!}} \left(\sum_{j \in \mathbb{Z}} \hat{H}(j)\delta_{i+j-n,0}\right).
						\end{align*}
						The above can be written as
						\begin{align*}
							a_n= \frac{1}{\| \Psi_n(z)\|^2_{\lambda}} \sum_{i=0}^{n}\overline{\frac{\Psi_n^{(n-i)}(0)}{(n-i)!}} \hat{H}(n-i).
						\end{align*}
\end{example}
%%%%%%%%%%%%%%%
\begin{example}
For the inner product
\begin{equation*}
							\langle f,g\rangle_{\lambda}= \int_{|z|=1} f(z)\overline{g(z)} \frac{dz}{2\pi\iota z}+\lambda \int_{|z|=1} f^{\prime}(z)\overline{g^{\prime}(z)} \left( 1+ \epsilon \frac{z+z^{-1}}{2}\right)\frac{dz}{2\pi\iota z}
\end{equation*}
where $0<\epsilon<1$, the corresponding $n$-th Sobolev orthogonal polynomials $S_n(z)$, satisfies the differential equation
\begin{equation*}
\lambda\left(z^2S_n^{\prime\prime}(z)+\left[z+\frac{\epsilon(z^2-1)}{\epsilon z^2+2z+\epsilon}\right]S_n^{\prime}(z)\right)+\frac{2z}{\epsilon z^2+2z+\epsilon}S_n(z)= \|S_n(z)\|^2_{\lambda}z^n.
\end{equation*}
Since $w_2(z)=1+\frac{\epsilon}{2}(z+z^{-1})$, implies $\hat{w_2}(0)=1, \hat{w_2}(1)=\frac{\epsilon}{2}, \hat{w_2}(-1)=\frac{\epsilon}{2}$. Now, choose $H(z)=z^m$, where $m$ is a fixed number and satisfies $1\leq m \leq n-1$. Then $\hat{H}(j)= \delta_{j,m}$, and $H(z) \in L^2(d\mu_2)$. Now consider the differential equation
\begin{align*}
\mathscr{L}(y)(z)= z^m  \quad \text{for}\quad z \in \mathbb{T} = \left\{z: \left|z \right|=1\right\}.
\end{align*}
Hence by Theorem \ref{solution of the certain types of diff eqn using sobolev poly}, there exists $f \in HS^2_{w_2}(\mathbb{D})$, such that  $f(z)= \sum_{k=0}^{\infty}a_k S_k(z)$ and satisfies  $\mathscr{L}(f)(z)=H(z)$ a.e in $\mathbb{T}$. To find $a_n$, from  \eqref{coefficient of the sobolev expansion}, we can write
\begin{align}\label{coefficients in the 3rd example}
a_n= \frac{1}{\| S_n(z)\|^2_{\lambda}} \sum_{i=0}^{n}\overline{\frac{S_n^{(n-i)}(0)}{(n-i)!}}\hat{w_2}(i+m-n).
\end{align}
$i+m-n \in \{ -1,0,1 \}$, implies $i=n-m$, $i=n-m+1$, $i=n-m-1$, we can write \eqref{coefficients in the 3rd example} as
\begin{equation*}
a_n= \frac{1}{\| S_n(z)\|^2_{\lambda}}\left[\overline{\frac{S_n^{(m)}(0)}{m!}}+\overline{\frac{S_n^{(m-1)}(0)}{(m-1)!}}\frac{\epsilon}{2}+\overline{\frac{S_n^{(m+1)}(0)}{(m+1)!}}\frac{\epsilon}{2}\right],
\end{equation*}
where $m$ is defined as earlier.
\end{example}
%%%%%%%%%%%%%%%
\begin{example}
Consider the following inner product
\begin{equation*}
\langle f,g\rangle_{\lambda}= \int_{|z|=1} f(z)\overline{g(z)} \frac{1-|\alpha|^2}{|z-\alpha|^2}\frac{dz}{2\pi \iota z}+\lambda \int_{|z|=1} f^{\prime}(z)\overline{g^{\prime}(z)} \frac{|z-\beta|^2}{1+|\beta|^2}\frac{dz}{2\pi\iota z}
\end{equation*}
where $|\alpha|<1$ and $|\beta|<1$.	The above inner product  is known as the Bernstein-Christoffel Sobolev inner product on the unit circle. We denote  the corresponding sequence of monic orthogonal polynomials by $\{\tilde{\Psi}_n(z)\}_{n\geq 0}$. Then
$\tilde{\Psi}_n(z)$ satisfies the differential equation
\begin{equation*}
\lambda\left(z^2\tilde{\Psi}_n^{\prime\prime}(z)+\left[z+ \frac{\beta -\overline{\beta}z^2}{|z-\beta|^2}\right]\tilde{\Psi}_n^{\prime}(z)\right)+\frac{(1-|\alpha|^2)(1+|\beta|^2)}{|z-\alpha|^2 |z-\beta|^2}\tilde{\Psi}_n(z)= \sum_{k \in \mathbb{Z}} C_k z^k,
\end{equation*}
where
\begin{align*}
C_{-k}&== \alpha^{n+k}+ \sum_{j=1}^{n} \frac{\tilde{\Psi}^{(n-j)}_n(0)}{(n-j)!} \alpha^{n+k-j}, \quad \text{for} \quad k\geq 1,\\	
C_k &= \alpha^{n-k}+ \sum_{j=1}^{n} \frac{\tilde{\Psi}_n^{(n-j)}(0)}{(n-j)!} \overline{\alpha}^{k+j-n},\quad \text{for} \quad 0\leq k \leq n-1, \\
C_n &= \| \tilde{\Psi}_n(z)\|^2_{\lambda},\\	
C_k&=\overline{\alpha}^{k-n}+ \sum_{j=1}^{n}\frac{\tilde{\Psi}_n^{(n-j)}(0)}{(n-j)!} \overline{\alpha}^{j+k-n},\quad \text{for} \quad k > n,
\end{align*}
and for $j=0,1,\ldots, n-1$, $C_j$'s satisfies the following recurrence relation:
\begin{equation*}
							(1+|\beta|^2)C_j = \beta C_{j+1}+\overline{\beta} C_{j-1}.
\end{equation*}
Note that, $	\hat{w_2}(0)=1, \hat{w_2}(1)= \frac{-\overline{\beta}}{1+|\beta|^2}, \hat{w_2}(-1)= \frac{-\beta}{1+|\beta|^2}, \hat{w_2}(k)=0$,  for $ |k| \geq 2$.
						
\noindent	Now, for any $H(z) \in L^2(d\mu_2)$, if we consider the differential equation \eqref{differential eqn on the unit circle}, then by Theorem \ref{solution of the certain types of diff eqn using sobolev poly}, we can find  $f \in HS^2_{w_2}(\mathbb{D})$, such that $f(z)= \sum_{k=0}^{\infty}a_k \tilde{\Psi}_k(z)$, and  it satisfies  $\mathscr{L}(f)(z)=H(z)$ a.e in $\mathbb{T}$, where $a_n$'s are given by
$$
a_n= \frac{1}{\| \tilde{\Psi}_n(z)\|^2_{\lambda}} \sum_{i=0}^{n}  \overline{\frac{\tilde{\Psi}^{(n-i)}_n(0)}{(n-i)!}} \left[ \hat{H}(n-i)-\frac{\overline{\beta}}{1+|\beta|^2}\hat{H}(n-i-1)- \frac{\beta}{1+|\beta|^2} \hat{H}(n+i+1) \right].
$$
\end{example}
					\section{Operator-Theoretic and Spectral Aspects}
					\noindent In this section, we study the operator-theoretic structure associated with the Sobolev inner product \eqref{Sobolev inner product with restrictive conditions on the measure}. The differential operator obtained in Theorem \ref{Main Theorem 1} naturally induces a sesquilinear form on the Hardy–Sobolev space $HS^2_{w_2}(\mathbb{D})$. This provides a variational framework for the Sobolev orthogonality and connects the present setting with the theory of unbounded operators on Hilbert spaces.Throughout this section, we consider the  operator  $\mathscr{L}:\mathscr{D}(\mathscr{L})\rightarrow L_{+}^2\left( d\mu_2\right)$, defined  by
					\begin{align}\label{Diff operator with diff domain}
						\mathscr{L}(f(z))=\lambda\left(z^2f^{\prime\prime}(z)+\left[z+z^2\frac{w_2^{\prime}(z)}{w_2(z)}\right]f^{\prime}(z)\right)+\frac{G_{\mu_1}(z)}{w_2(z)}f(z),
					\end{align}
					where $\mathscr{D}(\mathscr{L}) = \{ f \in HS^2_{w_2}(\mathbb{D}) : \mathscr{L}(f)\in L_{+}^2(d\mu_2)\}.$ By Theorem \ref{Main Theorem 1}, the above also satisfies $ \langle f,g\rangle_{\lambda}=\langle\mathscr{L}(f) ,g\rangle_{L_{+}^2(d\mu_2)} \quad \forall f,g \in \mathscr{D}(\mathscr{L}).$ Define the sesquilinear form $B: HS^2_{w_2}(\mathbb{D}) \times HS^2_{w_2}(\mathbb{D}) \to \mathbb{C} $, by $B(f,g)= \langle f,g \rangle_{\lambda}$.  By the Cauchy-Schwarz inequality, $\left| B(f,g)\right| \leq \|f\|_{\lambda} \|g\|_{\lambda}$. Since the norm $\|.\|_{\lambda}$ is equivalent to the $\|.\|_{HS^2_{w_2}(\mathbb{D})}$, there exists a constant $K>0$ such that
					\begin{align*}
						\left| B(f,g)\right| \leq K \|f\|_{HS^2_{w_2}(\mathbb{D})} \|g\|_{HS^2_{w_2}(\mathbb{D})}.
					\end{align*}
					Hence, $B$ is bounded. Again, the norm equivalance between $\|.\|_{\lambda}$ and $\|.\|_{HS^2_{w_2}(\mathbb{D})}$ implies there exist a constant $C>0$ such that
					\begin{align*}
						\left| B(f,f)\right|= \|f\|^2_{\lambda} \geq C \|f\|_{HS^2_{w_2}(\mathbb{D})}.
					\end{align*}
					Therefore, $B$ is coercive. Let $H \in L^2_{+}(d\mu_2)$. Define the linear functional $F_{H}(g) = \langle H, g\rangle_{L^2_{+}(d\mu_2)}$. Then it can be easily seen that
					\begin{align*}
						\left| F_{H}(g)\right|\leq \|H\|_{L^2_{+}(d\mu_2)} \|g\|_{L^2_{+}(d\mu_2)} \leq C_1\|H\|_{L^2_{+}(d\mu_2)}\|g\|_{HS^2_{w_2}(\mathbb{D})}.
					\end{align*}
					Thus $F_{H}$ is a bounded linear functional on $HS^2_{w_2}(\mathbb{D})$. Therefore, by the well-known Lax-Milgram theorem, there exist a unique $f \in HS^2_{w_2}(\mathbb{D})$ such that $B(f,g) = F_{H}(g)$, for all $g \in HS^2_{w_2}(\mathbb{D})$. That is, $\langle f, g \rangle_{\lambda} = \langle H, g\rangle_{L^2_{+}(d\mu_2)}$ for all $g \in HS^2_{w_2}(\mathbb{D})$. So, we can write $\langle \mathscr{L}(f),g \rangle_{L^2_{+}(d\mu_2)}= \langle H, g\rangle_{L^2_{+}(d\mu_2)}$. Since $HS^2_{w_2}(\mathbb{D})$ is dense in $L^2_{+}(d\mu_2)$, we have $\mathscr{L}(f)=H$, in the weak sense. Note that, by using the  coercitivity of $B$, the equation $\mathscr{L}(f)=H$, admits a unique weak solution in $HS^2_{w_2}(\mathbb{D})$. Again, a sesquilinear  form is closed, if $HS^2_{w_2}(\mathbb{D})$ is complete with respect to the form norm given by $\|f\|_{B}= \sqrt{B(f,f)+\|f\|_{L^2_{+}(d\mu_2)}}$. Since $\left(HS^2_{w_2}(\mathbb{D}), \|.\|_{\lambda}\right)$ is complete, therefore $B$ is closed by using the norm equivalance between $\|.\|_{B}$ and $\|.\|_{\lambda}$.
					\begin{proposition}
						Let $\mathscr{L}:\mathscr{D}(\mathscr{L})\subset L_{+}^2\left( d\mu_2\right)  \rightarrow L_{+}^2\left( d\mu_2\right)$ be the differential operator defined by \eqref{Diff operator with diff domain}. Then $\mathscr{L}$ is densely defined, symmetric, closable.
					\end{proposition}
					\begin{proof}
						Symmetry follows from Theorem \ref{Main Theorem 1}. Since analytic polynomials are dense in $L^2_{+}(d\mu_2)$, and every analytic polynomials belongs to $\mathscr{D}(\mathscr{L})$, it follows that $\mathscr{D}(\mathscr{L})$ is dense in $L^2_{+}(d\mu_2)$. Hence $\mathscr{L}$ is densely defined. Since every densely defined symmetric operator on a Hilbert space is closable, $\mathscr{L}$ is closable.
					\end{proof}
					\noindent Since $\left\{\frac{\Psi_n(z)}{\|\Psi_n\|_{\lambda}}\right\}_{n\geq 0}$ forms a complete orthonormal system in $HS^2_{w_2}(\mathbb{D})$,  for every $f \in HS^2_{w_2}(\mathbb{D})$, $f(z)= \sum_{n=0}^{\infty} \frac{\langle f(z), \Psi_n(z)\rangle_{\lambda}}{\|\Psi_n\|^2_{\lambda}} \Psi_n(z),$ with convergence in $HS^2_{w_2}(\mathbb{D})$. We now define the reproducing kernel of $\left( HS^2_{w_2}(\mathbb{D}), \|.\|_{\lambda}\right)$, by $K_{\lambda}(z,w)= \sum_{n=0}^{\infty} \frac{\Psi_n(z)\overline{\Psi_n(w)}}{\|\Psi_n\|^2_{\lambda}}$. It is easy to see that
					\begin{align*}
						\langle f(w), K_{\lambda}(w,z)\rangle_{\lambda} &= \sum_{n=0}^{\infty} \frac{\langle f(w), \Psi_n(w)\rangle_{\lambda}}{\|\Psi_n\|^2_{\lambda}} \langle \Psi_n(w), \sum_{m=0}^{\infty} \frac{\Psi_m(w)\overline{\Psi_m(z)}}{\|\Psi_m\|^2_{\lambda}} \rangle_{\lambda}\\&= \sum_{n=0}^{\infty} \frac{\langle f(w), \Psi_n(w)\rangle_{\lambda}}{\|\Psi_n\|^2_{\lambda}} \langle \Psi_n(w),\Psi_n(w)\rangle_{\lambda}\frac{\Psi_n(z)}{\|\Psi_n\|^2_{\lambda}}\\&=\sum_{n=0}^{\infty} \frac{\langle f(z), \Psi_n(z)\rangle_{\lambda}}{\|\Psi_n\|^2_{\lambda}} \Psi_n(z)=f(z),
					\end{align*}
					for every $f \in HS^2_{w_2}(\mathbb{D})$. Note that, \eqref{boundedness of kernel} implies $K_{\lambda}(.,z) \in HS^2_{w_2}(\mathbb{D})$. Now for $H \in L^2_{+}(d\mu_2)$, the weak formulation of the equation $\mathscr{L}(f)=H$ can be written as $\langle f, \phi \rangle_{\lambda} = \langle H, \phi \rangle_{L^2_{+}(d\mu_2)}$, for every $\phi \in HS^2_{w_2}(\mathbb{D})$. Since $K_{\lambda}(.,z) \in HS^2_{w_2}(\mathbb{D})$, we can choose $\phi(z)= K_{\lambda}(. , z)$. Using that, we get
					\begin{align}
						f(z)= \langle f(.), K_{\lambda}(. , z)\rangle_{\lambda} = \int_{\mathbb{T}} H(\xi) K_{\lambda}(\xi,z) d\mu_2(\xi).
					\end{align}
					So, $f(z)= \int_{\mathbb{T}} H(\xi) K_{\lambda}(\xi,z) d\mu_2(\xi)$ is the unique weak solution of the equation $\mathscr{L}(f)=H$, for $H \in L^2_{+}(d\mu_2)$. We now discuss about the self-adjoint extension of the operator $\mathscr{L}$ associated with the sesquilinear form $B(f,g)$. The following theorem is a classical result in the literature and serves as an important aspect for our investigation.
					\begin{theorem}\cite{1980- Weidmann- Linear operator in Hilbert spaces}\label{self adjoint extension and sesquilinear form}
						Let $\left(H, \langle .,.\rangle\right)$be a Hilbert space and lel $H_1$ be a dense subspace of $H$. Assume that a scalar product $\langle.,. \rangle_1$ is defined on $H_1$ in such a way that $\left( H_1, \langle ., .\rangle_{1} \right)$ is a Hilbert space and with some $\kappa >0$ we have $\kappa\|f\|^{2}<\|f\|_{1}^{2}$ for all $\forall f\in H_{1}$ . Then there exists exactly one self-adjoint operator $T$ on $H$ such that
						\begin{align*}
							\mathscr{D}(T) \subset H_1 \quad \text{and} \quad \langle Tf, g \rangle =\langle f,g \rangle_{1} \quad \text{for} \quad f \in \mathscr{D}(T),  \quad g \in H_1 .
						\end{align*}
						$T$ is bounded from below with lower bound $\kappa$. The operator $T$ can be defined by the equation
						\begin{align*}
							\mathscr{D}(T)= \left\{ f \in H_1 : \quad \exists \quad  \text{an} \quad \hat{f} \in H \quad \text{such that} \quad \langle f, g\rangle_{1} = \langle \hat{f}, g \rangle  \quad \forall g \in H_1\right\},
						\end{align*}
						where $Tf= \hat{f}$, and $\mathscr{D}(T)$ is dense in $H_1$ with respect to $\|.\|_{1}$.
					\end{theorem}
					\noindent Combining the above arguments with Theorem \ref{self adjoint extension and sesquilinear form}, we deduce the existence of a unique positive self-adjoint operator $A: \mathscr{D}(A)\subset L^2_{+}(d\mu_2) \to L^2_{+}(d\mu_2)$ associated with the sesquilinear form $B(f,g)$, where $\mathscr{D}(A)$ is the set of all functions $f\in HS^2_{w_2}(\mathbb{D})$ that satisfy the following:
					\begin{align*}
						\exists\,h\in L^2_{+}(d\mu_2)\quad
						\text{ such that} \quad 	\langle f,g\rangle_{\lambda} =\langle h,g\rangle_{L^2_{+}(d\mu_2)}, \quad  \forall\,g\in HS^2_{w_2}(\mathbb{D}).
					\end{align*}
					
				\noindent 	Then $Af=h$. Now, for arbitrary $ f \in \mathscr{D}(\mathscr{L})$, we get  $\mathscr{L}(f) \in L^2_{+}(d\mu_2)$. Since $B(f,g)= \langle \mathscr{L}(f),g \rangle_{L^2_{+}(d\mu_2)}$, for all $g \in HS^2_{w_2}(\mathbb{D})$. Hence the functional $g \to B(f,g)$ is represented by the vector $\mathscr{L}(f) \in L^2_{+}(d\mu_2)$. By the definition of the operator associated with the form $B$, it follows that $f \in \mathscr{D}(\mathscr{A)}$ and $Af= \mathscr{L}f$. Since $f \in \mathscr{D}(\mathscr{L})$ was arbitrary, we obtain $\mathscr{D}(\mathscr{L}) \subset \mathscr{D}(A)$ and $Af = \mathscr{L}f$, $f \in \mathscr{D}(\mathscr{L})$. Consequently, $\mathscr{L} \subset A$. \vspace{0.3cm}\newline
					\noindent Based on our above discussions,	several interesting problems remain open for future investigation. One possible direction is to examine whether the differential characterization obtained in this work can be extended to weaker regularity assumptions on the underlying measures, including measures with singular components. It would also be of interest to study higher-order Sobolev inner products and determine the corresponding differential equations satisfied by the associated Sobolev orthogonal polynomials. Furthermore, the spectral properties of the positive self-adjoint operator associated with the Sobolev sesquilinear form, including its spectrum, compactness of the resolvent and possible spectral asymptotics, deserve further study. Another natural problem is to investigate the asymptotic behaviour and zero distribution of these Sobolev orthogonal polynomials.

%%%%%%%%%%%%%%%%%%%%%%%%%%%%%%%%%%%%%%%%%%%%%%%%%%%%%%%%%%%%%%%%%%%%%%%%%%%%%%%%%%%%%%%%%%%%%%%%%%%%%%%%%%%%%%%%%%%%%%%%%%%%%%%%%%%%%%%%%%%%%%%%%					

\section*{Declarations}

\noindent
{\bf{\underline{Corresponding Author}}}.
A. Swaminathan, Department of Mathematics, IIT Roorkee, Roorkee, 247 667, India, Email: a.swaminathan@ma.iitr.ac.in

\noindent
{\bf{\underline{Ethical Approval}}}. No such approval is required as this work does not involve any such human and/or animal studies.

\noindent
{\bf{\underline{Data Availability}}}. Data sharing not applicable to this article as no datasets were generated or analysed during the current study.

\noindent
{\bf{\underline{Conflict of Interest}}}. There is no conflict of interest related to this manuscript.

\noindent
{\bf{\underline{Funding}}}.
This work was supported by the Project No. NBHM/RP-1/2019 of National Board for Higher Mathematics (NBHM), DAE, Government of India.

\noindent
{\bf{\underline{Competing Interest}}}. The authors have no relevant financial or non-financial interests to disclose. There are no competing interest related to this manuscript.

\noindent
{\bf{\underline{Authors contribution}}}. All authors contributed equally. All authors read and approved the final manuscript.

\end{document}